\documentclass[11pt]{amsart}
\usepackage{amsmath,amssymb,amsthm}
\usepackage[dvipsnames]{xcolor}
\usepackage{graphicx}
\usepackage[margin=1in]{geometry}
\usepackage{hyperref}
\usepackage{enumitem}

\renewcommand{\MR}[1]{\href{https://mathscinet.ams.org/mathscinet-getitem?mr=#1}{MR~#1}}

\theoremstyle{plain}
\newtheorem{theorem}{Theorem}[section]
\newtheorem{lemma}[theorem]{Lemma}
\newtheorem{corollary}[theorem]{Corollary}
\theoremstyle{definition}
\newtheorem{example}[theorem]{Example}
\newtheorem{remark}[theorem]{Remark}
\newtheorem{definition}[theorem]{Definition}

\numberwithin{equation}{section}

\begin{document}

\title[Removability of the Fundamental Singularity]{Criterion for the Removability of the Fundamental Singularity for the Second-order Parabolic Equations and its Consequences}

\author{Ugur G. Abdulla}
\address{Analysis and PDE Unit, Okinawa Institute of Science and Technology, 1919-1 Tancha, Onna-son, Okinawa 904-0495, Japan}
\email{Ugur.Abdulla@oist.jp}

\author{Daniel P. Tietz}
\address{Analysis and PDE Unit, Okinawa Institute of Science and Technology, 1919-1 Tancha, Onna-son, Okinawa 904-0495, Japan}
\email{Daniel.Tietz@oist.jp}


\begin{abstract}
We prove the Kolmogorov-Petrovsky-type necessary and sufficient condition for the removability of the fundamental boundary singularity, and equivalently for the uniqueness in the singular Dirichlet problem for the second-order parabolic equations in divergence form. In the probabilistic context, the result provides an asymptotic law for the conditional Markov process associated with the corresponding Kolmogorov-Fokker-Planck equation.  
\end{abstract}

\maketitle

\section{Introduction and the Main Result}

We study the operator
\begin{equation}\label{main_parabolic_equation}
L_A = \partial_t - \operatorname{div} (A(x,t)\nabla_{x}),
\end{equation}
where $\nabla_{x} = (\partial_{x_1},\dots,\partial_{x_N})^\top$ denotes the spatial gradient in $\mathbb{R}^N, N\geq 1$, $\partial_{x_i}, \partial_t$ denote the partial derivatives in space and time, and $(x,t) \mapsto A(x,t) = (a_{ij}(x,t))_{ij}$ is a real, symmetric, matrix-valued function on $\mathbb{R}^{N+1}$ such that for some $\lambda \in (0,1]$
\begin{equation}\label{A:A_elliptic}
\lambda |\xi|^2 \leq \sum_{i,j=1}^N a_{ij}(x,t) \xi_i \xi_j \leq \lambda^{-1} |\xi|^2
\end{equation}
for every $(x,t) \in \mathbb{R}^{N+1}$ and every $\xi \in \mathbb{R}^{N}$. With $|\cdot|$ we denote the usual Euclidean norm in $\mathbb{R}^N$. For points in $\mathbb{R}^{N+1}$ we use the notation $z = (x,t)$ or $\zeta = (\xi,\tau)$ with $x, \xi \in \mathbb{R}^N$ and $t,\tau \in \mathbb{R}$. Furthermore, we assume the entries of $A$ are $C^\infty$ and that there exists a compact set $K_0 \subset \mathbb{R}^{N+1}$ such that
\[
    a_{ij}(z) = \delta_{ij}, \quad i,j = 1,\dots,N, \quad \text{if } z \in \mathbb{R}^{N+1}\setminus K_0.
\]
Under these assumptions, the fundamental solution $\Gamma_A(z,\zeta)$ for the operator $L_A$ exists, and is $C^\infty$ off the diagonal in $\mathbb{R}^{N+1} \times \mathbb{R}^{N+1}$. 
Let
\[
    h(x,t) := \Gamma_A(x,t,0,0)
\]
be a fundamental solution with the pole at $\mathcal{P}=(0,0)$. It is a distributional solution of the Cauchy problem
\[
\begin{cases}
    L_A h = 0 \quad \text{in } \ \mathbb{R}_+^{N+1}, \\
    h = \delta_0 \quad \text{on } \mathbb{R}^N \times \{ t = 0\},
\end{cases}
\]
where $\delta_0$ is the Dirac measure with support at $x = 0$. 
The singularity of $h$ at $\mathcal{P}$, called the \textit{fundamental singularity}, is non-removable for the operator $L_A$ in $\mathbb{R}_+^{N+1}$, i.e., the Cauchy problem in $\mathbb{R}_+^{N+1}$ has infinitely many solutions in the class $\mathcal{O}(h)$ at $\mathcal{P}$.

Let $\Omega \subset \mathbb{R}^{N+1}_+$ be an arbitrary open set and $\partial \Omega \cap \{ t = 0\} = \{\mathcal{P}\}$. The goal of this paper is to find a criterion for the removability of the fundamental singularity for $\Omega$. Let $g: \partial \Omega \rightarrow \mathbb{R}$ be a boundary function such that $g/h$ is bounded and Borel measurable. We study the singular parabolic Dirichlet problem
\begin{equation}\label{SPDP}
\tag{SPDP}
\begin{cases}
L_A u = 0 & \text{in } \Omega,\\
u = g & \text{on } \partial \Omega\setminus \{\mathcal{P}\},\\
u = \mathcal{O}(h) & \text{at } \mathcal{P}.
\end{cases}
\end{equation}
Solutions of \eqref{SPDP} are understood in the Perron sense (see Section~\ref{subsection:perron_method_and_parabolic_measure}). Without prescribing the behavior of $u/h$ at $\mathcal{P}$, there exists either one and only one or infinitely many solutions of \eqref{SPDP}. We aim to find a necessary and sufficient condition for open sets $\Omega$ for the uniqueness of the solution to \eqref{SPDP}. We will call the fundamental singularity removable for $\Omega$ if \eqref{SPDP} has a unique solution.

To characterize the removability of the fundamental singularity, we formulate the following key problem.
Let
\[
\Omega_n := \Omega \cap \{ t > n^{-1}\}, \quad n=1,2,\dots
\]
and $u_n$ the unique solution of the Dirichlet problem
\begin{equation*} \label{dirichlet_problem_omega_n}
\begin{cases}
L_A u_n = 0 & \text{in } \Omega_n,\\
u_n = 0 & \text{on } \partial \Omega_n \cap \{ t > n^{-1}\},\\
u_n = h(x,n^{-1}) & \text{on } \partial \Omega_n \cap \{ t = n^{-1}\}.
\end{cases}
\end{equation*}
From the maximum principle, it follows that
\[
0 \leq u_{n+1}(x,t) \leq u_n(x,t) \leq h(x,t) \quad \text{on } \Omega_n.  
\]
Hence, there exists a limit function
\[
u_*(x,t) = \lim_{n \rightarrow \infty} u_n(x,t), \quad (x,t) \in \Omega,
\]
which satisfies \eqref{SPDP}, with $g\equiv 0$, by the Harnack convergence theorem and 
\[
0 \leq u_*(x,t) \leq h(x,t), \quad (x,t) \in \Omega.  
\]
The following is a key problem for the characterization of the fundamental singularity:

\underline{Problem $\mathcal{A}$:} Is $u_* \equiv 0$ or $u_* \not\equiv  0$ in $\Omega$?

The goal of this paper is to present a full characterization of the removability of the fundamental singularity for a class of open sets $\Omega\subset\mathbb{R}_+^{N+1}$ such that for some $\delta>0$
 \begin{align*}
\Omega \cap \{ 0 < t < \delta\} :=\left\{(x,t) \in \mathbb{R}^{N+1} : \left\lVert x \right\rVert_{\widetilde{A}}^2 < 4 t \log \rho(t),~ 0 < t < \delta \right\},
\end{align*} 
where $\rho \in C(0,\delta)$, $\rho > 0$, $\rho(t) \uparrow \infty$, $t \log \rho(t) \rightarrow 0$ as $t \downarrow 0$; $\widetilde{A}:= (\widetilde{a}_{ij}) = (a_{ij}(0,0))$ is the constant coefficient matrix frozen at the pole $\mathcal{P}$; \ $ \left\lVert \cdot \right\rVert_A$ is the weighted norm in $\mathbb{R}^N$ generated by the matrix $A$:
\[
\left\lVert x \right\rVert_{A}^2 = \langle x,x\rangle_{A}, \    \langle x,y \rangle_A := \langle A^{-1} x, y\rangle,
\]
and $\langle \cdot, \cdot\rangle$ is the standard Euclidean inner product in $\mathbb{R}^N$. 
The main result of this paper reads:
\begin{theorem}\label{theorem:main_result}
    $u_* \equiv 0$ (or $u_* \not\equiv 0$), that is to say the \eqref{SPDP} has a unique (or infinitely many) solution(s) in $\Omega$ according as the integral
    \begin{equation}\label{integral_test}
            \int_{0^+} \frac{|\log \rho(t)|^{N/2}}{t \rho(t)}\,\mathrm{d}t
    \end{equation}
    diverges (or converges).
\end{theorem}  
This generalizes the result of \cite{abdulla2024removability} for the heat equation, when $A \equiv I_N$ is the identity matrix \cite[Theorem~I.2]{abdulla2024removability}.
\begin{example}\label{example:divergent_convergent_integral_test}
For the functions
\begin{align*}
    \rho_1(t) &:= |\log t|^{1 + \varepsilon},  \quad \rho_2(t) := |\log t|\cdot \log_2^{\frac{N+2}{2}+\varepsilon} t,\\
    \rho_k(t) &:= |\log t|\cdot \log_2^{\frac{N+2}{2}} t \cdot \prod_{i=3}^{k-1} \log_i t \cdot \log_k^{1 + \varepsilon} t, \quad k \geq 3,
\end{align*}
with 
\[
    \log_2 t = \log |\log t|, \qquad \log_k t = \log \log_{k-1} t, \quad k = 3,4,\dots,
\]
the integral \eqref{integral_test} is divergent (or convergent) according as $\varepsilon=0$ (or $\varepsilon>0$). 

Hence, for arbitrary integer $k\geq 4$, for the domains
\begin{equation}\label{itlogdom}
 \left\lVert x \right\rVert_{\widetilde{A}}^2 < 4t \Big [ \log_2 t + \Big (\frac{N}{2}+1\Big )\log_3t+\cdots + (1+\varepsilon) \log_kt \Big ]
 \end{equation}
$u_* \equiv 0$ (or $u_* \not\equiv 0$), that is to say the \eqref{SPDP} has a unique (or infinitely many) solution(s) in $\Omega$ according as $\varepsilon=0$ (or $\varepsilon >0$). 
\end{example}
It is essential that the criterion for the removability of the fundamental singularity for the general parabolic PDE \eqref{main_parabolic_equation} is expressed in terms of the parabolic operator with constant coefficient matrix frozen at the singularity point. All examples of domains given in \eqref{itlogdom} can produce a counterexample when the singularity is removable for the heat equation  ($A=I_N$), and is not removable for the heat equation with diffusion coefficient $1-\varepsilon$ ($A=(1-\varepsilon)I_N$) \cite{abdulla2024removability}. 

{\bf Probabilistic Counterpart:} Similar to \cite{doob2001classical}, one can introduce the notion of a conditional Markov process (or $h$-Markov process) as a Markov process with generator being a differential operator \eqref{main_parabolic_equation} (with reversed time) conditioned on the positive $L_A$-parabolic function $h$. Assume $\{x(t)=(x_1(t),...,x_N(t)): t\geq 0, P_\bullet\}$ is an $N$-dimensional $h$-Markov process, and $P_\bullet(B)$ is the probability of the event
$B$ as a function of the starting point $x(\tau)$ with $\tau>0$. It is an almost surely continuous process whose sample functions never leave $\mathbb{R}^{N+1}_+$ and proceed downward, that is, in the direction of decreasing $t$. In fact, almost every path starting at $x(\tau)$ has a finite lifetime $\tau$ and tends to the boundary point $\mathcal{P}$ as $t\downarrow 0$. Let $r(t)=\left\lVert x(t) \right\rVert_{\widetilde{A}}, 0< t \leq \tau$, be the $\widetilde{A}$-radial part of the $h$-Markovian path starting at $x(\tau)$. Consider the event
\[ {\bf B}=\Big [ \quad\text{the set} \ \{0<t\leq \tau: r(t)>l(t)\} \quad\text{clusters to} \ 0 \Big ].  \]
Kolmogorov's $01$ law implies that $P_{x(\tau)}({\bf B})=0$ or $1; l$ is said to belong to the lower class if the probability is $1$ and to the upper class otherwise. 
The probabilistic analog of Theorem~\ref{theorem:main_result} states that if $l\in \uparrow$ and if $t^{-1/2}l\in \downarrow$ for small $t>0$, then $l$ belongs to the upper class or to the lower class according as the integral \eqref{integral_test} converges or diverges. In particular, for arbitrary integer $k\geq 4$ and $l^2(t)$ as in the right-hand side of \eqref{itlogdom} belongs to the upper or lower class according as $\varepsilon>0$ or $\varepsilon\leq 0$.

\subsection{Historical Comments}
The major problem in the analysis of PDEs is understanding the nature of singularities of solutions to the PDEs reflecting the natural
phenomena. It would be convenient to make some remarks on the analysis of singularities for the 
second-order elliptic and parabolic PDEs. The solvability, in some generalized sense, of the classical DP for the Laplace equation in a bounded open set $E \subset \mathbb{R}^N$,
with prescribed data on $\partial E$, is realized within the class of resolutive boundary functions, identified by Perron's method and its Wiener \cite{wiener1924,wiener1924dirichlet}  and
Brelot \cite{brelot1971} refinements. Such a method is referred to as the PWB method, and the corresponding solutions are PWB solutions. Paralleling the
theory of PWB solutions, the DP for the heat equation in an arbitrary open set is solvable within the class of resolutive boundary functions \cite{bauer1966}.
We refer to \cite{doob2001classical} and \cite{watson2012introduction} for an account of the theory. Wiener, in his pioneering works \cite{wiener1924,wiener1924dirichlet} proved a necessary and sufficient condition for the finite boundary point $x_0 \in \partial E$ to be regular in terms of the ``thinness'' of the complementary set in the neighborhood of $x_0$.
The question of removability of isolated singularities for the linear second-order elliptic and parabolic PDEs was settled in Refs. \cite{serrin1966,aronson1964,aronson1965,aronson1968}. 
The Wiener criterion for the boundary continuity of harmonic functions became a canonical result driving the boundary regularity theory for the elliptic and parabolic PDEs. In 1928, Kolmogorov posed a problem in the seminar on probability theory at the Moscow State University, asking if the bounded solution of the heat equation in $\Omega=\{|x|<f(t), -\infty<t<0\}\subset \mathbb{R}^2$, with $f\in C(-\infty,0]$ such that $f(-\infty)=+\infty, f \uparrow +\infty, (-t)^{-1/2} f \uparrow +\infty$ as $t \downarrow -\infty$, will always be trivial if it vanishes on the boundary. Kolmogorov's motivation for posing this problem was a connection to the probabilistic problem of finding asymptotic behavior at infinity of the standard Brownian path. In 1935, Petrovsky proved a necessary and sufficient condition for the regularity of the characteristic top boundary point for the heat equation in the domain of revolution \cite{petrovsky1935} (see also Ref. \cite{abdulla2005multidimensional}).
In the same paper, he also presented a solution of the Kolmogorov problem for the special domain of revolution in the 2D case. The results formed the so-called Kolmogorov-Petrovsky test for the asymptotic behavior of the standard Brownian path as $t \downarrow 0$ and $t \uparrow +\infty$, and opened a path for the deep connection between the regularity theory of elliptic and parabolic PDEs and asymptotic properties of the associated Markov processes \cite{ito1996}.
The geometric iterated logarithm test for the regularity of the boundary point for an arbitrary open set with respect to the heat equation is proved in Ref. \cite{abdulla2003}. 
Paralleling the Wiener regularity theory, Wiener's criterion for the regularity of the finite boundary point for the heat equation was formulated in Ref. \cite{lanconelli1973} along with the proof of the irregularity assertion. 
The problem was solved in Ref. \cite{evans1982wiener}, where the regularity assertion was proved. 
The result of \cite{evans1982wiener} was extended to the class of linear second-order divergence-form parabolic PDEs with $C^1$-Dini continuous coefficients in Refs. \cite{garofalo1988wiener} and \cite{fabes1989wiener}. 
In Ref. \cite{littman1963regular}, it is proved that the Wiener test for the regularity of finite boundary points concerning a second-order divergence form uniformly elliptic operator with bounded measurable coefficients coincides with the classical Wiener test for the boundary regularity of harmonic functions. The Wiener test for the regularity of finite boundary points for linear degenerate elliptic equations is proved in Ref. \cite{fabes1982}. 
The Wiener test for the regularity of finite boundary points for quasilinear elliptic equations was settled in Refs. \cite{mazya1976,gariepy1977,kilpelaeinen1994}. Nonlinear potential theory was developed along the same lines as classical potential theory for the Laplace operator, for which we refer to Ref. \cite{heinonen1993}. 
To solve the DP in an unbounded open set, Brelot introduced the idea of compactifying $\mathbb{R}^N$ into $\mathbb{R}^N \cup \{\infty\}$, where $\infty$ is the point at $\infty$ of $\mathbb{R}^N$ \cite{brelot1944}. 
The PWB-method is extended to the compactified framework, thus providing a powerful existence and uniqueness result for the DP in arbitrary open sets in the class of resolutive boundary functions. The new concept of regularity of $\infty$ was introduced in Ref. \cite{abdulla2007wienerlaplace} for the classical DP, and in Ref. \cite{abdulla2008wienerheat} for its parabolic counterpart. 
The DP with a bounded Borel measurable boundary function has one and only one, or infinitely many solutions without prescribing the boundary value at $\infty$. The point at $\infty$ is called regular if there is a unique solution, and it is called irregular otherwise. 
Equivalently, in the measure-theoretical context, the new concept of regularity or irregularity of $\infty$ is introduced according to whether the harmonic measure of $\infty$ is null or positive. 
In Ref. \cite{abdulla2007wienerlaplace}, the Wiener criterion for the regularity of $\infty$ in the classical DP for the Laplace equation in an open set $E \subset \mathbb{R}^N$ with $N \geq 3$ is proved. 
In Ref. \cite{abdulla2012regularity} it is proved that the Wiener criterion at $\infty$ for the linear second-order divergence-form elliptic PDEs with bounded measurable coefficients coincides with the Wiener criterion at $\infty$ for the Laplacian operator. The Wiener criterion at $\infty$ for the heat equation is proved in Ref. \cite{abdulla2008wienerheat}. 
Remarkably, the Kolmogorov problem is a particular case of the problem of uniqueness of the bounded solution of the parabolic Dirichlet problem in an arbitrary open set in $\mathbb{R}^{N+1}$ without prescribing the limit of the solution at $\infty$. 
Hence, the Wiener criterion at $\infty$ proved in Ref. \cite{abdulla2008wienerheat} presents a full solution to the Kolmogorov problem. 
The new Wiener criterion at $\infty$ for the elliptic and parabolic PDEs broadly extends the role of the Wiener regularity theory in mathematics. 
The Wiener test at $\infty$ arises as a global characterization of uniqueness in boundary value problems in arbitrary unbounded open sets. 
From a topological point of view, the Wiener test at $\infty$ arises as a thinness criterion at $\infty$ in fine topology. 
In a probabilistic context, the Wiener test at $\infty$ characterizes asymptotic laws for the Markov processes whose generator is a given differential operator. 
The counterpart of the new Wiener test at a finite boundary point leads to uniqueness in a Dirichlet problem for a class of unbounded functions growing at a certain rate near the boundary point; a criterion for the removability of singularities and/or for unique continuation at the finite boundary point: let $E \subset \mathbb{R}^N$, $N \geq 3$ be an open set, and $x_0 \in \partial E$ be a finite boundary point. 
Consider a singular Dirichlet problem for the linear second-order uniformly elliptic PDE with bounded measurable coefficients in a class $\mathcal{O}(|x - x_0|^{2-N})$ as $x \rightarrow x_0$. 
In Ref. \cite{abdulla2012regularity} it is proved that the Wiener test at $x_0$ is a necessary and sufficient condition for the unique solvability of the singular Dirichlet problem, and equivalently for the removability of the fundamental singularity at $x_0$. 
In \cite{abdulla2018}, an appropriate 2D analog of this result is established. 
Let $E \subset \mathbb{R}^2$ be a Greenian open set, and $x_0 \in \partial E$ be a boundary point (finite or $\infty$). 
Consider a singular Dirichlet problem for the linear second-order uniformly elliptic operator with bounded measurable coefficients in the class $\mathcal{O}(\log |x - x_0|)$ if $x_0$ is finite, and in a class of functions with logarithmic growth if $x_0 = \infty$. 
In Ref. \cite{abdulla2018} it is proved that the Wiener criterion at $x_0$ is a necessary and sufficient condition for the unique solvability of the singular Dirichlet problem, and equivalently for the removability of the logarithmic singularity. 
Precisely, in Ref. \cite{abdulla2018} the concept of log-regularity (or log-irregularity) of the boundary point (finite or $\infty$) is introduced according to whether its log-harmonic measure is null or positive. The removability of the logarithmic singularity is expressed in terms of the Wiener criterion for the log-regularity of $x_0$. 

Full characterization of the fundamental boundary singularity, and equivalently, the unique solvability of the singular Dirichlet problem for the heat equation is completed in recent papers \cite{abdulla2024removability,abdulla2025wienertest}. The results are threefold. In \cite{abdulla2025wienertest}, a new concept of $h$-capacity is introduced, and a new Wiener-type criterion for the ``geometric'' characterization of the removability of the fundamental singularity for arbitrary open sets in terms of the fine-topological thinness of the complementary set near the singularity point is proved.
In the special case when the surface of revolution, or its sheared image, forms the boundary of the open set near the singularity point, in \cite{abdulla2024removability}, a Kolmogorov-Petrovsky-type test to characterize the removability of the singularity and uniqueness is established. Finally, in the special case when a continuous graph locally represents the boundary of the open set, in \cite{abdulla2025wienertest}, the minimal thinness criterion for the removability of the singularity is expressed in terms of the minimal regularity of the boundary manifold at the singularity point. In the probabilistic context, the results of \cite{abdulla2024removability,abdulla2025wienertest} establish an asymptotic law for the $h$-Brownian motion. In general, the papers \cite{abdulla2024removability,abdulla2025wienertest} outline a program for the full characterization of singularities for the elliptic and parabolic PDEs. 

The goal of this paper is to prove a Kolmogorov-Petrovsky-type test for the removability of the fundamental singularity, and for the uniqueness of the solution to the singular parabolic Dirichlet problem for general parabolic operators in divergence form with $C^\infty$-coefficients. In the probabilistic context, the result reveals the asymptotic law for the conditional Markov process associated with the corresponding Kolmogorov-Fokker-Planck equation.

\section{Preliminary Results}

\subsection{Perron Method and Parabolic Measure}\label{subsection:perron_method_and_parabolic_measure}
In this section, we collect some known results from parabolic potential theory and the Perron method for the singular parabolic Dirichlet problem \eqref{SPDP}; see \cite{doob2001classical,watson2012introduction,abdulla2024removability}.

A smooth solution of the PDE $L_Au=0$ is called an $L_A$-parabolic function. A bounded open set $U \subset \mathbb{R}^{N+1}$ is called regular if for each continuous function $f:\partial U \rightarrow \mathbb{R}$ there exists a unique $L_A$-parabolic function $H_f^U: U \rightarrow \mathbb{R}$, such that
\[
\lim_{z \rightarrow w} H_f^U(z) = f(w), \quad w \in \partial U.
\]
A function $u$ is called $L_A$-superparabolic in $\Omega \subset \mathbb{R}^{N+1}$ if it satisfies the following conditions:
\begin{enumerate}
    \item $- \infty < u \leq \infty$, $u < \infty$ on a dense subset of $\Omega$;
    \item $u$ is lower semicontinuous;
    \item For each regular open set $U \subset \Omega$ and each $L_A$-parabolic function $v \in C(\overline{U})$, the inequality $u \geq v$ on $\partial U$ implies $u \geq v$ in $U$.
\end{enumerate}
A function $u$ is called $L_A$-subparabolic if $-u$ is $L_A$-superparabolic. We denote the class of all $L_A$-superparabolic functions by $\mathcal{S}(\Omega)$ and the class of all $L_A$-subparabolic functions by $-\mathcal{S}(\Omega)$.
A function $u = v/h$ is called $h$-parabolic, $h$-superparabolic, or $h$-subparabolic in $\Omega$ if $v$ is $L_A$-parabolic, $L_A$-superparabolic, or $L_A$-subparabolic. We write $\mathcal{S}_h(\Omega)$ and $-\mathcal{S}_h(\Omega)$ for the class of $h$-superparabolic and $h$-subparabolic functions in $\Omega$.
Given a boundary function $f$ on $\partial \Omega$, consider the $h$-parabolic Dirichlet problem ($h$-PDP):\\
{\it Find an $h$-parabolic function $u$ in $\Omega$ such that}
\[
    u = f \quad \text{on } \partial \Omega.
\]
It follows that an $h$-parabolic function $u = v/h$ is a bounded solution of the $h$-PDP if and only if $v$ is a solution of \eqref{SPDP} with $g = fh$.

The upper and lower Perron solutions of the $h$-PDP are defined as
\begin{align*}
& {}^h \overline{H}_f^\Omega := \inf \left\{ u \in \mathcal{S}_h(\Omega): \liminf_{z \rightarrow w,~ z \in \Omega} u \geq f(w) \quad \text{for all } w \in \partial \Omega \right\}, \\
& {}^h \underline{H}_f^\Omega := \sup \left\{ u \in -\mathcal{S}_h(\Omega): \limsup_{z \rightarrow w,~ z \in \Omega} u \leq f(w) \quad \text{for all } w \in \partial \Omega \right\},
\end{align*}
and the boundary function $f$ is called {\it resolutive} if they coincide. The central result of the classical potential theory establishes that any boundary function $f \in C(\partial \Omega)$, and therefore any bounded Borel measurable function $f$ is $h$-resolutive, and the unique Perron solution of the $h$-PDP is given by
\[
    {}^h H_f^\Omega := {}^h \overline{H}_f^\Omega = {}^h \underline{H}_f^\Omega.
\]
Note that the indicator function of any Borel measurable boundary subset is also $h$-resolutive.
\begin{definition}
Let $g: \partial \Omega \rightarrow \mathbb{R}$ be a boundary function such that $g/h$ is bounded and Borel measurable. Then $g$ is called a resolutive boundary function of \eqref{SPDP}, if $f=g/h$ (extended to $\mathcal{P}$) is $h$-resolutive for the $h$-PDP. The function
\[
H_g^\Omega := h {}^h H_f^\Omega
\]
is called a generalized solution of \eqref{SPDP}.
\end{definition}
In particular, for the resolutive boundary function $g$ we have
\[
\underline{H}_g^\Omega = \overline{H}_g^\Omega = H_g^\Omega
\]
where
\begin{align*}
& \overline{H}_g^\Omega := \inf \left\{u \in \mathcal{S}(\Omega): \liminf_{z \rightarrow w,~ z \in \Omega} \frac{u}{h} \geq \liminf_{z \rightarrow w,~ z \in \partial \Omega} \frac{g}{h} \quad \text{for all } w \in \partial \Omega\right\}, \\
& \underline{H}_g^\Omega := \sup \left\{u \in -\mathcal{S}(\Omega): \limsup_{z \rightarrow w,~ z \in \Omega} \frac{u}{h} \leq \limsup_{z \rightarrow w,~ z \in \partial \Omega} \frac{g}{h} \quad \text{for all } w \in \partial \Omega\right\}.
\end{align*}
Note that the unique solution $H_g^\Omega$ of \eqref{SPDP} is constructed by prescribing the behavior of the ratio $H_g^\Omega/h$ at $\mathcal{P}$. There are the following open questions:
\begin{itemize}
    \item Would a unique solution of \eqref{SPDP} still exist if the limit of the ratio of the solution to $h$ at $\mathcal{P}$ is not prescribed? In particular, is the fundamental singularity at $\mathcal{P}$ removable?
    \item What if the boundary datum $g / h$ on $\partial \Omega$, while being continuous at $\partial \Omega \setminus \{ \mathcal{P} \}$, does not have a limit at $\mathcal{P}$? Is \eqref{SPDP} uniquely solvable?
\end{itemize}
\underline{Problem $\mathcal{B}$:} How many bounded solutions do we have without prescribing the value at $\mathcal{P}$?\\

The $h$-parabolic measure is defined and analyzed in \cite[Chapter XVIII]{doob2001classical}, in the case of the heat equation. These results can be generalized as follows. For a given boundary Borel subset $A \subset \partial \Omega$, denote the indicator function of $A$ as $1_{A}$. Indicator functions of the Borel measurable subsets of $\partial \Omega$ are resolutive. The $h$-parabolic measure of the boundary Borel subset $A$ is defined as
\[
\mu_\Omega^h(z, A)={}^h H_{1_{A}}^\Omega(z),
\]
where $z \in \Omega$ is a reference point. It is said that $A$ is an $h$-parabolic measure null set if $\mu_\Omega^h(\cdot, A)$ vanishes identically in $\Omega$. If this is not the case, $A$ is a set of positive $h$-parabolic measure. In particular, the $h$-parabolic measure of $\{\mathcal{P}\}$ is well defined:
\[
\mu_{\Omega}^{h}(\cdot,\{\mathcal{P}\}):= {}^{h} H_{1_{\{\mathcal{P}\}}}^{\Omega}(\cdot).
\]
The following formula is true for the unique solution $H_g^\Omega$ of \eqref{SPDP}:
\[
H_g^\Omega(z)=h(z) \int_{\partial \Omega} \frac{g(w)}{h(w)} \mu_\Omega^h(z, \mathrm{d} w), \quad z \in \Omega.
\]
We have
\[
H_g^\Omega(z)=h(z) \int_{\partial \Omega \setminus\{\mathcal{P}\}} \frac{g(w)}{h(w)} \mu_\Omega^h(z, \mathrm{d}w)+\overline{f} h(z){}^{h} H_{1_{\{\mathcal{P}\}}}^\Omega(z), \quad z \in \Omega,
\]
where $\overline{f}$ is a prescribed limit value of $H_g^\Omega/h$ at $\mathcal{P}$. This demonstrates that the uniqueness of the solution $u$ of \eqref{SPDP} without prescribing $u/h$ at $\mathcal{P}$ is equivalent to whether or not $\mathcal{P}$ is an $h$-parabolic measure null set.\\
\underline{Problem $\mathcal{C}$:} Given $\Omega$, is the $h$-parabolic measure of $\{\mathcal{P}\}$ null or positive?\\

Problems $\mathcal{B}$ and $\mathcal{C}$ are equivalent to Problem $\mathcal{A}$. The connection follows from the formula \cite{abdulla2024removability}:
\begin{equation*}\label{connection_parabolic_measure_perron}
u_*(z)=h(z){ }^{h} H_{1_{\{\mathcal{P}\}}}^\Omega(z), \quad z \in \Omega.
\end{equation*}

\begin{definition}
$\mathcal{P}$ is said to be $h$-regular for $\Omega$ if it is an $h$-parabolic measure null set. Conversely, $\mathcal{P}$ is $h$-irregular if it has a positive $h$-parabolic measure.
\end{definition}

The next lemma expresses the fact that the property of $h$-regularity of the singularity point is local and order-preserving.
\begin{lemma}\label{lemma:regularity_subsets} (\cite[Lemma IV.2]{abdulla2024removability})
$\ $
\begin{enumerate}
\item If $\Omega_1 \subset \Omega_2 \subset \mathbb{R}^{N+1}_+$, then
\begin{enumerate}
    \item ${}^h H_{1_{\{\mathcal{P}\}}}^{\Omega_2} \equiv 0 \Longrightarrow {}^h H_{1_{\{\mathcal{P}\}}}^{\Omega_1} \equiv 0$;  
    \item ${}^h H_{1_{\{\mathcal{P}\}}}^{\Omega_1} \not\equiv 0 \Longrightarrow {}^h H_{1_{\{\mathcal{P}\}}}^{\Omega_2} \not\equiv 0$.
\end{enumerate}
\item Let $\Omega \subset \mathbb{R}^{N+1}_+$, and $\Omega_\delta := \Omega \cap \{ t<\delta \}$, $\delta > 0$. Then ${}^h H_{1_{\{\mathcal{P}\}}}^{\Omega} \equiv 0$ if and only if ${}^h H_{1_{\{\mathcal{P}\}}}^{\Omega_\delta} \equiv 0$ for some (and equivalently for all) $\delta>0$.
\end{enumerate}
\end{lemma}

\subsection{Estimates of the Fundamental Solution}
The goal of this section is to present the results on the estimation of the fundamental solution of the second-order parabolic PDE, which are essential to prove the main result of the paper. 
Let 
\begin{align*}
    L_{\widetilde{A}} := \partial_t - \operatorname{div} (\widetilde{A}\nabla_{x}),
\end{align*}
be a parabolic operator with constant coefficients frozen at the pole $\mathcal{P}$, i.e., $\widetilde{A} := (\widetilde{a}_{ij}) = (a_{ij}(0,0))$.
For the operator $L_{\widetilde{A}}$ the fundamental solution with pole at $(\xi,\tau)$ is explicitly known and given by
\[
\Gamma_{\widetilde{A}}(x,t,\xi,\tau) = \begin{cases}
    C_{\widetilde{A}} (4 \pi (t - \tau))^{-N/2} \exp \left(-\frac{\left\lVert x - \xi \right\rVert^2_{\widetilde{A}}}{4 (t - \tau)} \right),~ x \in \mathbb{R}^N,~ t > \tau,\\
    0,~ t \leq \tau,~ (x,t) \neq (\xi,\tau)
\end{cases}
\]
with $C_{\widetilde{A}} = (\det \widetilde{A})^{-1/2}$. We set
\[
h_0(x,t) := \Gamma_{\widetilde{A}}(x, t,0,0).
\]
The following is a two-sided estimate of the fundamental solution of the parabolic operator through the fundamental solution of the various heat operators.
\begin{lemma}\label{lemma:aronson_estimate_fundamental_solution} \cite{aronson1967bounds}
    There exist positive constants $\alpha_1, \alpha_2$ and $K$ such that
    \begin{equation}\label{arsest}
        K \Gamma_{\alpha_1 I_N} (x - \xi, t - \tau) \leq \Gamma_A(x,t,\xi,\tau) \leq K^{-1} \Gamma_{\alpha_2 I_N} (x - \xi, t - \tau)
    \end{equation}
    for all $(x,t),(\xi,\tau) \in \mathbb{R}^N \times [0,T_0]$ with $t > \tau$. Note that $\Gamma_{\alpha_i I_N}$ are the fundamental solutions for the scaled heat operators $H_{\alpha_i} := \partial_t - \alpha_i \Delta_x$.
\end{lemma}  
We define a parabolic ball as a region surrounded by the level set of the fundamental solution of the adjoint operator: 
\begin{align*}
    \Omega_A(z,r) := \left\{ \zeta \in \mathbb{R}^{N+1} : \Gamma_{A}(z,\zeta) > (4 \pi r)^{-N/2}\right\}.
\end{align*}
Note that the ``center'' of the balls is on top. Alternatively, we define the adjoint heat ball as a region surrounded by the level set of the fundamental solution:
\begin{align*}
    \widetilde{\Omega}_A(\zeta,r) := \left\{ z \in \mathbb{R}^{N+1} : \Gamma_{A}(z,\zeta) > (4 \pi r)^{-N/2}\right\}.
\end{align*}
\begin{remark}
    By Lemma \ref{lemma:aronson_estimate_fundamental_solution} it follows that
    \begin{gather}
        \Omega_{\alpha_1 I_N}(z,rK^{2/N}) \subset \Omega_A(z,r) \subset  \Omega_{\alpha_2 I_N}(z,rK^{-2/N})\label{emb1}\\
        \widetilde{\Omega}_{\alpha_1 I_N}(\zeta,rK^{2/N}) \subset \widetilde{\Omega}_A(\zeta,r) \subset  \widetilde{\Omega}_{\alpha_2 I_N}(\zeta,rK^{-2/N})\label{emb2}
    \end{gather}
\end{remark}
The following is the asymptotic expansion of the fundamental solution for a parabolic operator in divergence form with $C^\infty$-coefficients. 
\begin{lemma}\label{lemma:Asymptotic_expansion_GL} (\cite[Theorem 2.1]{garofalo1989asymptotic})
    Let $K$ be a sufficiently small connected compact neighborhood of zero in $\mathbb{R}^N$. For $x,\xi \in K$, $x \neq \xi$, let $\Gamma_A(x,t,\xi,0)$ denote the fundamental solution of the operator $L_A$ with pole at $(\xi,0)$. Then as $t \rightarrow 0^+$ we have the asymptotic expansion
    \begin{equation}\label{asf}
        \Gamma_A(x,t, \xi,0) \sim C_{A(\xi,0)} (4 \pi t)^{-N/2} \exp \left( - \frac{d^2(x,\xi,t)}{4t}\right)\sum_{j = 0}^\infty t^j u_j(x,\xi,t), 
    \end{equation}
    where $C_{A(\xi,0)}:=(\det A(\xi,0))^{-1/2}$ and $d(x,\xi,t)$ denotes the geodesic distance between $x,\xi$ on the Riemannian manifold $(K,g_{ij}(t))$, where for all fixed $t \geq 0$ the matrix function on $K$ is given by $g_{ij}(t) = a^{ij}(\cdot, t)$ with $A^{-1}(\cdot,t) = (a^{ij}(\cdot,t))_{ij}$. 
    The asymptotic expansion is in the sense that there exist $T>0$ and $(u_j)_{j \in \mathbb{N}}$ with $u_j \in C^\infty(K \times K \times [0,T])$ and $u_0(\xi,\xi,0)=1$, such that for
    \[
        w_k(x,\xi,t) = \Gamma_A(x,t,\xi,0) - C_{A(\xi,0)} (4 \pi t)^{-N/2} \exp \left( - \frac{d^2(x,\xi,t)}{4t}\right)\sum_{j = 0}^k t^j u_j(x,\xi,t)
    \]
    we have 
    \begin{equation}\label{asf1}
        w_k(x,\xi,t) = \mathcal{O}\left(t^{k + 1 - N/2} \exp \left(- \frac{\delta|x - \xi|^2}{4t} \right) \right), \quad t \rightarrow 0^+,
    \end{equation}
    where $\delta > 0$ depends on the dimension and the ellipticity constant. 
\end{lemma}
\begin{remark}\label{remark:expansion_general_pole}
    Let $\zeta=(\xi,\tau)\in\mathbb{R}^{N+1}$, and $d(\cdot,\cdot,t)$ denotes a geodesic distance on $(\mathbb{R}^N,g_{ij}(t))$. Applying Lemma \ref{lemma:Asymptotic_expansion_GL}, we obtain for $t \rightarrow \tau^+$
        \[
        \Gamma_A(x,t,\xi,\tau) \sim C_{A(\zeta)}(4 \pi (t-\tau))^{-N/2} \exp \left( - \frac{d^2(x,\xi,t)}{4(t-\tau)}\right)\sum_{j = 0}^\infty (t-\tau)^j u_j(x,\xi,t-\tau),
        \]
    where $u_j$ depends also on $\tau$ and $u_0(\xi,\xi,0)=1$. There is an $\varepsilon>0$ such that this expansion, and \eqref{asf1} with $t$ replaced by $t-\tau$, are uniform in $\zeta\in\mathbb{R}^{N+1}$ and $|x-\xi|\le\varepsilon$. Indeed, the asymptotic formula in \eqref{asf} depends only on $N$, $\lambda$ and bounds for the derivatives of $A$, and these bounds are uniform since $A=I_N$ outside $K_0$.
\end{remark}
We can now define the parabolic balls with geodesic distance 
\begin{align*}
    \Omega_g(z,r):=& \left\{ \zeta \in \mathbb{R}^{N+1} : C_{A(\zeta)}(4 \pi (t - \tau))^{-N/2} \exp \left( - \frac{d^2(x,\xi,t)}{4(t - \tau)}\right) > (4 \pi r)^{-N/2},~\tau < t\right\},\\
    \widetilde{\Omega}_g(\zeta,r):=& \left\{ z \in \mathbb{R}^{N+1} : C_{A(\zeta)}(4 \pi (t - \tau))^{-N/2} \exp \left( - \frac{d^2(x,\xi,t)}{4(t - \tau)}\right) > (4 \pi r)^{-N/2},~\tau < t\right\}.
\end{align*}
The following corollary is an easy consequence of Lemma \ref{lemma:Asymptotic_expansion_GL} and Remark \ref{remark:expansion_general_pole}. 
\begin{corollary}\label{corollary:small_bounds_fundamental_solution}
        For any $\theta > 1$ there exists an $r_0 = r_0(\theta,L_A) > 0$ such that for all $r \leq r_0$, we have
        \begin{align}\label{equivalence_fundamental_geodesic}
            &\theta^{-1} C_{A(\zeta)}(4 \pi (t - \tau))^{-N/2} \leq \exp \left( \frac{d^2(x,\xi,t)}{4(t - \tau)}\right) \Gamma_A(z,\zeta)
            \leq \theta C_{A(\zeta)}(4 \pi (t - \tau))^{-N/2},
        \end{align}
        where either
        \begin{equation}
            z \in \mathbb{R}^{N+1},~\zeta \in \mathcal{A} := \Omega_A(z,r) \cup \Omega_g(z,r),\label{cond1}
            \end{equation}
    or
    \begin{equation}
            \zeta \in \mathbb{R}^{N+1},~z \in \mathcal{B} := \widetilde{\Omega}_A(\zeta,r) \cup \widetilde{\Omega}_g(\zeta,r).\label{cond2}
        \end{equation}
\end{corollary}
\begin{proof}
Adopting the notation
\[ R_k := C_{A(\zeta)}^{-1} (4 \pi (t - \tau))^{N/2} \exp \left( \frac{d^2(x,\xi,t)}{4(t - \tau)}\right) \Gamma_A(z,\zeta) -  \sum_{j = 0}^k (t-\tau)^j u_j(x,\xi,t-\tau),\]
from \eqref{asf1} and Remark \ref{remark:expansion_general_pole} we obtain the asymptotic estimate
  \begin{equation}\label{asf2}
        R_k = \mathcal{O}\left((t-\tau)^{k + 1} \exp \left(\frac{d^2(x,\xi,t) -\delta|x - \xi|^2}{4(t-\tau)} \right) \right), \quad t \rightarrow \tau^+,
    \end{equation}
        where $\delta>0$ is selected so that in the neighborhood of the singularity point we have  \cite[Eq. (2.33)]{garofalo1989asymptotic}
        \begin{align*} 
         \beta |x - \xi|^2 \geq d^2(x,\xi,t) \geq \delta |x - \xi|^2.
        \end{align*}
        We can therefore estimate
        \[
            R_k = \mathcal{O}\left((t-\tau)^{k+1} \exp \left(\frac{(\beta -\delta)|x - \xi|^2}{4(t-\tau)} \right) \right), \quad t \rightarrow \tau^+.
        \]
        From the second estimate of \eqref{arsest} in Lemma~\ref{lemma:aronson_estimate_fundamental_solution}, and from the embeddings on the right-hand side of \eqref{emb1}, \eqref{emb2}, it follows that
        if either $z\in\mathbb{R}^{N+1}, \zeta\in \Omega_{A}(z,r)$ or $\zeta\in\mathbb{R}^{N+1}, z\in \widetilde{\Omega}_{A}(\zeta,r)$, then we have  
                \begin{align*}
            &K^{-1} (4 \pi \alpha_2 (t - \tau))^{-N/2} \exp \left(- \frac{|x - \xi|^2}{4 \alpha_2 (t-\tau)} \right) > (4 \pi r)^{-N/2},
        \end{align*}
        and therefore,
        \begin{equation}\label{estim1}
            R_k = \mathcal{O}\left((t-\tau)^{k+1} \left( \frac{r K^{-2/N}}{\alpha_2(t - \tau)}\right)^{\frac{\alpha_2(\beta - \delta)N}{2}}\right), \quad t \rightarrow \tau^+.
        \end{equation}
        On the other hand, if $z\in\mathbb{R}^{N+1}, \zeta\in\Omega_g(z,r)$ or $\zeta\in\mathbb{R}^{N+1}, z\in \widetilde{\Omega}_g(\zeta,r)$ we have
        \[
            \exp \left(\frac{d^2(x,\xi,t)}{4(t-\tau)} \right) < C_{A(\zeta)}\Big (\frac{r}{t-\tau}\Big )^{\frac{N}{2}},
        \]
        and therefore,
        \begin{equation}\label{estim2}
            R_k = \mathcal{O}\left(r^{N/2}(t - \tau)^{k + 1 - N/2} \exp\left(-\frac{\delta |x - \xi|^2}{4(t - \tau)} \right) \right), \quad t \rightarrow \tau^+.
        \end{equation}
        Let the positive integer $\bar{k}$ be fixed such that
        \begin{equation}\label{estim3}
         \bar{k}\geq \max \Big (\frac{\alpha_2(\beta - \delta)N}{2}; \frac{N}{2}\Big ). 
         \end{equation}
   In all these balls $|x-\xi|\to0$ and $t-\tau\to0$ as $r\to0$, uniformly in $z,\zeta$. Hence from \eqref{estim1}, \eqref{estim2} it follows that
   \begin{equation}\label{estim4}
   R_{\bar{k}}=o(1), \ \text{as} \ r\to 0^+.
   \end{equation}    
   For a given $\theta>1$, due to the regularity of functions $u_j$, and the coefficient matrix $A$ there exists $r_0>0$ such that for all $r\leq r_0$, and $z,\zeta$ selected as in \eqref{cond1},\eqref{cond2} we have
   \begin{gather}
   \frac{1-\theta}{2\theta} < R_{\bar{k}} < \frac{\theta-1}{2}, \label{cond3}\\
   \frac{1-\theta}{2\theta} <  \sum_{j = 0}^{\bar{k}} (t-\tau)^j u_j(x,\xi,t-\tau) -1< \frac{\theta-1}{2}, \label{cond4}
    \end{gather}
    which implies the desired estimation \eqref{equivalence_fundamental_geodesic}.
\end{proof}
\begin{remark}\label{remark:relation_singularity_heat_balls}
    For the parabolic ball with geodesic distance $\Omega_g(z,r)$ it follows that
    \[
        \Omega_g(z,r\theta^{-2/N}) \subset \Omega_A(z,r) \subset \Omega_g(z,r\theta^{2/N}),
    \]
    and
    \[
        \widetilde{\Omega}_g(\zeta,r\theta^{-2/N}) \subset \widetilde{\Omega}_A(\zeta,r) \subset \widetilde{\Omega}_g(\zeta,r\theta^{2/N}),
    \]
    for all $r \in (0,r_0)$.
    Indeed, for $\zeta \in \Omega_A(z,r)$ we have
    \[
        C_{A(\zeta)}(4 \pi (t - \tau))^{-N/2} \exp \left( - \frac{d^2(x,\xi,t)}{4(t - \tau)}\right) \geq \theta^{-1} \Gamma_A(z,\zeta) \geq (4 \pi r \theta^{2/N})^{-N/2},
    \]
    which implies $\zeta \in \Omega_g(z,r\theta^{2/N})$. 
    For $\zeta \in \Omega_g(z,r\theta^{-2/N})$ we have
    \[
        \Gamma_A(z,\zeta) \geq \theta^{-1} C_{A(\zeta)}(4 \pi (t - \tau))^{-N/2} \exp \left( - \frac{d^2(x,\xi,t)}{4(t - \tau)}\right) \geq (4 \pi r )^{-N/2},
    \]
    which implies that  $\zeta \in \Omega_A(z,r)$.
    Since $C_{A(\zeta)} \rightarrow C_{\widetilde{A}}$ as $\zeta\to\mathcal{P}$, for every $\theta>1$ the estimate \eqref{equivalence_fundamental_geodesic} remain valid with $C_{\widetilde{A}}$ instead of $C_\zeta$, provided that $r$ and the distance of $z$ (respectively $\zeta$) to $\mathcal{P}$ are sufficiently small. They will be used in this form in Section~\ref{section:proof_of_main_theorem}.
\end{remark}
It remains to establish the connection between the geodesic distance and $\left\lVert \cdot \right\rVert_{A(x,t)}$. 
\begin{remark}
    The weighted norms $\left\lVert \cdot \right\rVert_{\widetilde{A}}$ and $\left\lVert \cdot \right\rVert_{A(x,t)}$ are equivalent, and the following estimate is valid 
        \begin{equation}\label{norm_equivalence_frozen}
        \lambda_{\mathrm{min}}(\widetilde{A}A^{-1}(x,t)) \left\lVert \xi \right\rVert_{\widetilde{A}}^2 \leq \left\lVert \xi \right\rVert_{A(x,t)}^2 \leq \lambda_{\mathrm{max}}(\widetilde{A}A^{-1}(x,t)) \left\lVert \xi \right\rVert^2_{\widetilde{A}}, \quad \forall \xi \in \mathbb{R}^N,
    \end{equation}
    where $ \lambda_{\mathrm{min}}(\cdot)$ (or $ \lambda_{\mathrm{max}}(\cdot)$) are the smallest (or largest) eigenvalues of the positive definite matrix.
\end{remark} 
\begin{lemma}\label{lemma:equivalence_geodesic_frozen_norm}
For $M > 0$ there exist two constants $C_1 = C_1(M) \leq 1$ and $C_2 = C_2(M) \geq 1$ such that
\begin{equation}\label{equivalence_geodesic_frozen_norm}
    C_1 \left\lVert x - \xi \right\rVert_{A(y,s)} \leq d(x,\xi,t) \leq C_2 \left\lVert x - \xi \right\rVert_{A(y,s)},
\end{equation}
for all $(x,t),(\xi,\tau),(y,s) \in \mathbb{R}^{N+1}$ with $|x - \xi|$, $|y - \xi|$, $|t-s| <M$.
Furthermore, 
\[
\lim_{M \rightarrow 0} C_1(M) = 1, \quad \lim_{M \rightarrow 0} C_2(M) = 1.
\]
\end{lemma}
\begin{proof}
Recall that by the uniform ellipticity of $L_A$ there exist constants $\alpha, \beta$ such that
\[
    \alpha |x - \xi| \leq d(x,\xi,t) \leq \beta |x - \xi|
\]
for $M$ small enough \cite[Eq. (2.33)]{garofalo1989asymptotic}. The geodesic distance is defined by
\[
d(x,\xi,t) := \inf_{\gamma} \int_0^1 \sqrt{\sum_{i,j=1}^N g_{ij}(\gamma(\eta),t)(\dot{\gamma}_i(\eta),\dot{\gamma}_j(\eta))}\,\mathrm{d}\eta,
\]
where $\gamma: [0,1] \rightarrow \mathbb{R}^N$ is any differentiable curve with $\gamma(0) = x$ and $\gamma(1) = \xi$.\\
For the upper bound we take $\gamma(\eta) = (1-\eta)x + \eta \xi$ and get that
\[
d(x,\xi,t) \leq \int_0^1 \sqrt{(x-\xi)^\top 
A^{-1}((1-\eta)x+\eta \xi,t)(x-\xi)} \,\mathrm{d}\eta.
\]
Hence
\begin{align*}
\frac{d(x,\xi,t)}{\left\lVert x - \xi \right\rVert_{A(y,s)}} &\leq \int_0^1 \sqrt{\frac{(x-\xi)^\top A^{-1}((1-\eta)x + \eta \xi,t)(x-\xi)}{(x-\xi)^\top A^{-1}(y,s)(x-\xi)}}\, \mathrm{d}\eta\\
&\leq \max_{\eta \in [0,1]}\sqrt{\lambda_{\mathrm{max}}(A(y,s)A^{-1}((1-\eta)x + \eta
\xi,t))}.
\end{align*}
We therefore set
\[
    C_2 := \max \left\{ 1; \max_{\eta \in [0,1]}\sqrt{\lambda_{\mathrm{max}}(A(y,s)A^{-1}((1-\eta)x + \eta
\xi,t))}\right\}.
\]
By the continuity of $A$ and its eigenvalues it follows that $C_2$ converges to $1$ for $M \rightarrow 0$ since 
\[
|(1-\eta)x+\eta \xi - y|\leq 2M, \quad |t-s| \leq M.
\]
For the lower bound we use the definition of $g_{ij}$ and write the geodesic distance as
\begin{align*}
d(x,\xi,t) &= \inf_{\gamma} \int_0^1 \sqrt{\sum_{i,j=1}^N a^{ij}(\gamma(\eta),t) (\dot{\gamma}_i(\eta),\dot{\gamma}_j(\eta))}\,\mathrm{d}\eta \\
&= \inf_{\gamma} \int_0^1 \left\lVert \dot{\gamma}(\eta)\right\rVert_{A(\gamma(\eta),t)} \,\mathrm{d}\eta.
\end{align*}
Now with the equivalence of norms \eqref{norm_equivalence_frozen} it follows
\begin{equation*}
    \inf_{\gamma} \int_0^1 \sqrt{\lambda_{\mathrm{min}}(A(y,s) A^{-1}(\gamma(\eta),t))} \left\lVert \dot{\gamma}(\eta) \right\rVert_{A(y,s)} \, \mathrm{d}\eta \leq d(x,\xi,t).
\end{equation*}
Set 
\begin{align*}
    C_1(\gamma) := \min_{\eta \in [0,1]} \sqrt{\lambda_{\mathrm{min}}(A(y,s) A^{-1}(\gamma(\eta),t))}.
\end{align*}
For all smooth curves, it follows by the triangle inequality for norms  that
\begin{align*}
    d(x,\xi,t) &\geq \inf_{\gamma} C_1(\gamma) \int_0^1 \left\lVert \dot{\gamma}(\eta)\right\rVert_{A(y,s)} \, \mathrm{d}\eta
    \geq \inf_{\gamma} C_1(\gamma) \left\lVert\int_0^1 \dot{\gamma}(\eta) \, \mathrm{d}\eta \right\rVert_{A(y,s)}\\
    &\geq \inf_{\gamma} C_1(\gamma) \left\lVert \gamma(1) - \gamma(0) \right\rVert_{A(y,s)}
    = \inf_{\gamma} C_1(\gamma) \left\lVert x - \xi \right\rVert_{A(y,s)}.
\end{align*}
It remains to study the dependence of $C_1$ on $\gamma$. 
By the uniform estimate \eqref{A:A_elliptic} and the geodesic distance in Euclidean space, it follows that 
\[
\lambda |x - \xi| = \lambda \inf_{\gamma} \int_0^1 |\dot{\gamma}(\eta)| \, \mathrm{d}\eta \leq d(x,\xi,t) \leq \lambda^{-1} \inf_{\gamma} \int_0^1 |\dot{\gamma}(\eta)| \, \mathrm{d}\eta = \lambda^{-1} |x - \xi|.
\]
Fix $\xi \neq x$. For arbitrary $0<\varepsilon < \lambda^{-1} |x - \xi|$ take any eligible curve $\gamma$ such that 
\[
\int_0^1 \left\lVert \dot{\gamma}(\eta)\right\rVert_{A(\gamma(\eta),t)} \,\mathrm{d}\eta \leq d(x,\xi,t) + \varepsilon.
\]
Now, we deduce that for all such curves $\gamma$ we have 
\begin{equation}\label{gammabound}
|\gamma(w) - \xi| < 2\lambda^{-2}|x-\xi|,  \ \forall  w \in [0,1].
\end{equation}
Indeed, for arbitrary $w \in [0,1)$ we have
\begin{align*}
   \lambda |\gamma(w) - \xi| \leq \lambda \int_w^1 |\dot{\gamma}(\eta)| \,\mathrm{d}\eta\leq \int_0^1 \left\lVert \dot{\gamma}(\eta) \right\rVert_{A(\gamma(\eta),t)} \,\mathrm{d}\eta\\ 
   \leq d(x,\xi,t) + \varepsilon \leq
   \lambda^{-1} |x - \xi| + \varepsilon \leq   2\lambda^{-1} |x - \xi|,    
\end{align*}
which implies \eqref{gammabound}. 
Since $\gamma$ and $\varepsilon$ were arbitrary, this implies that
\[
    C_1(\gamma) \geq \min_{|w - \xi| \leq 2 \lambda^{-2}|x-\xi|} \sqrt{\lambda_{\mathrm{min}}(A(y,s) A^{-1}(w,t))}.
\]
The lower bound in \eqref{equivalence_geodesic_frozen_norm} follows with
\[
C_1 := \min \left\{ 1; \min_{|w - \xi| \leq 2 \lambda^{-2}|x-\xi|} \sqrt{\lambda_{\mathrm{min}}(A(y,s) A^{-1}(w,t))}\right\},
\]
and $C_1 \rightarrow 1$ for $M \rightarrow 0$ since
\[
|w - y| \leq M(2 \lambda^{-2} + 1), \quad |t-s| \leq M.
\]
\end{proof}
Now we can prove the following estimate.
\begin{lemma}\label{lemma:estimate_fundamental_solution_with_asymptotic_expansion}
 Assume that for some $0<\gamma<\frac{1}{2}$
   \begin{equation}\label{est4}
   \lim\limits_{t\downarrow 0}\rho(t)t^{\gamma}=0.
   \end{equation}
   Then for all $\theta > 1$ there exist $r_0, T_0 > 0$ such that 
    \begin{equation}\label{mainestimate}
        \theta^{-1} \Gamma_{A(y, s)}(x - \xi, t - \tau) \leq \Gamma_A(x,t,\xi,\tau) \leq \theta \Gamma_{A(y, s)}(x - \xi, t - \tau), 
    \end{equation}
    for all $r \leq r_0$, $0 < t \leq T_0$, $(x,t) \in \Omega$, $(\xi,\tau) \in \overline{\Omega} \cap \left(\Omega_A((x,t),r) \cup \Omega_g((x,t),r)\right)$ with $0 \leq \tau < t/2$, $\tau \log \rho(\tau) < t \log \rho(t)$ and all $(y,s) \in \overline{\Omega}$ with $0 \leq s \leq t$.   
 In particular, we have
    \begin{equation}\label{est5}
    \theta^{-1} h_0(x,t) \leq h(x,t) \leq \theta h_0(x,t), \ (x,t) \in \Omega,
    \end{equation}
    for sufficiently small $t$.
\end{lemma}
\begin{proof} {\it Step 1.} First, we demonstrate that the main estimate \eqref{mainestimate} is valid if the following two conditions are satisfied
    \begin{gather}
  \lim\limits_{t\downarrow 0}      \left[1 - \min\limits_{|w - \xi| \leq 2 \lambda^{-2}|x-\xi|} \lambda_{\mathrm{min}}(A(y,s) A^{-1}(w,t))\right] \log \rho(t) =0,  \label{condition_min_eigenvalue} \\
\lim\limits_{t\downarrow 0}  \left[1 - \max\limits_{\eta \in [0,1]} \lambda_{\mathrm{max}}(A(y,s)A^{-1}((1-\eta)x + \eta \xi,t))\right] \log \rho(t) =0,  \label{condition_max_eigenvalue}
  \end{gather}
uniformly in $x$.    

Given arbitrary $\theta>1$, we fix $r_0$ such that for all $r<r_0$, the modified estimation \eqref{equivalence_fundamental_geodesic} is valid with $\theta$ replaced with $\theta^{1/3}$.
    Using the estimate \eqref{equivalence_geodesic_frozen_norm} of Lemma~\ref{lemma:equivalence_geodesic_frozen_norm} we have 
            \begin{gather}
           \exp \left( \frac{(1 - C_2^2)\left\lVert x - \xi \right\rVert_{A(y,s)}^2}{4(t - \tau)} \right) \leq     \exp \left( \frac{\left\lVert x - \xi \right\rVert_{A(y,s)}^2 - d^2(x,\xi,t)}{4(t - \tau)} \right)\nonumber\\
            \leq \exp \left( \frac{(1 - C_1^2)\left\lVert x - \xi \right\rVert_{A(y,s)}^2}{4(t - \tau)} \right). \label{est1}
            \end{gather}
            Using \eqref{norm_equivalence_frozen} and the assumption of the lemma, it follows that
            \begin{gather}
                \frac{\left\lVert x - \xi \right\rVert_{A(y,s)}^2}{4(t-\tau)} \leq \lambda_{\mathrm{max}}(\widetilde{A}A^{-1}(y,s)) \frac{\left\lVert x - \xi \right\rVert_{\widetilde{A}}^2}{4(t-\tau)}\nonumber\\
               \leq  \lambda_{\mathrm{max}}(\widetilde{A}A^{-1}(y,s)) \frac{4t \log \rho(t) + 4\tau \log \rho(\tau) + 8 \sqrt{t \log \rho(t) \tau \log \rho(\tau)}}{4(t-\tau)}\nonumber\\ \leq\lambda_{\mathrm{max}}(\widetilde{A}A^{-1}(y,s)) 8 \log \rho(t).\label{est2}
            \end{gather}
            Referring to the definitions of $C_1, C_2$ and the conditions \eqref{condition_min_eigenvalue}, \eqref{condition_max_eigenvalue}, from \eqref{est1} and \eqref{est2} it follows that
            \begin{equation}\label{est3}
                 \theta^{-1/3}\leq \exp \left( \frac{\left\lVert x - \xi \right\rVert_{A(y,s)}^2 - d^2(x,\xi,t)}{4(t - \tau)} \right)\leq \theta^{1/3}
            \end{equation}
            for $t$ small enough. Moreover, with $\zeta=(\xi,\tau)$ we have $\theta^{-1/3} \leq C_{A(\zeta)}/C_{A(y,s)} \leq \theta^{1/3}$ for $t$ small enough, since $\zeta\to\mathcal{P}$ and $(y,s)\to\mathcal{P}$ as $t\downarrow0$. From the modified \eqref{equivalence_fundamental_geodesic} and \eqref{est3}, the estimate \eqref{mainestimate} follows. 
            
            {\it Step 2.} Next, we demonstrate that the conditions \eqref{condition_min_eigenvalue}, \eqref{condition_max_eigenvalue} follow from the assumption \eqref{est4}.
  For arbitrary symmetric positive definite matrices $A,B \in \mathbb{R}^{N \times N}$, we note that $AB^{-1}$ is similar to the symmetric matrix $B^{-1/2}AB^{-1/2}=I_N+B^{-1/2}(A-B)B^{-1/2}$. Weyl's inequality for eigenvalues gives us for $i = 1,\dots,N$
  $$
    |\lambda_i (I_N+B^{-1/2}(A-B)B^{-1/2}) - \lambda_i (I_N) | \leq \left\lVert B^{-1/2}(A-B)B^{-1/2} \right\rVert_2,
  $$
  where $\left\lVert \cdot \right\rVert_2$ is the spectral norm. Since $\left\lVert B^{-1/2}(A-B)B^{-1/2} \right\rVert_2 \leq  \lVert B^{-1} \rVert_2 \left\lVert A-B \right\rVert_2$ we can deduce
  \begin{gather}
  \left|1 - \lambda_{\mathrm{min}}(AB^{-1})\right| \leq \left\lVert B^{-1} \right\rVert_2 \left\lVert A - B \right\rVert_2,\label{connection_eigenvalue_difference_matricies}\\
  \left|1 - \lambda_{\mathrm{max}}(AB^{-1})\right| \leq \left\lVert B^{-1} \right\rVert_2 \left\lVert A - B \right\rVert_2.  \label{connection_eigenvalue_difference_matricies2} 
  \end{gather}
Applying \eqref{connection_eigenvalue_difference_matricies} and \eqref{connection_eigenvalue_difference_matricies2}, we estimate \eqref{condition_min_eigenvalue}, \eqref{condition_max_eigenvalue} as follows: 
  \begin{gather}
  |1 - \min\limits_{|w - \xi| \leq 2 \lambda^{-2}|x-\xi|} \lambda_{\mathrm{min}}(A(y,s) A^{-1}(w,t))|\leq C \left\lVert A(y,s)-A(\bar{w},t) \right\rVert_2, \nonumber \\ 
|1 - \max\limits_{\eta \in [0,1]} \lambda_{\mathrm{max}}(A(y,s)A^{-1}((1-\eta)x + \eta \xi,t))| \leq C \left\lVert A(y,s)-A(\bar{x},t) \right\rVert_2, \nonumber
  \end{gather}
where $\bar{w}$ satisfies $|\bar{w} - \xi| \leq 2 \lambda^{-2}|x-\xi|$, and $\bar{x}=(1-\mu)x + \mu \xi$ for some $\mu\in [0,1]$. Since $A$ is a smooth matrix-function, by the equivalence of the matrix norms it follows that
 \begin{gather}
  |1 - \min\limits_{|w - \xi| \leq 2 \lambda^{-2}|x-\xi|} \lambda_{\mathrm{min}}(A(y,s) A^{-1}(w,t))|\leq C (|y-\bar{w}|+|t-s|), \label{est7} \\ 
|1 - \max\limits_{\eta \in [0,1]} \lambda_{\mathrm{max}}(A(y,s)A^{-1}((1-\eta)x + \eta \xi,t))| \leq C (|y-\bar{x}|+|t-s|). \label{est8}
  \end{gather}
By the assumptions of the Lemma, from \eqref{est7}, \eqref{est8}, it easily follows that for sufficiently small $t$ we have  
 \begin{gather}
  |1 - \min\limits_{|w - \xi| \leq 2 \lambda^{-2}|x-\xi|} \lambda_{\mathrm{min}}(A(y,s) A^{-1}(w,t))|\leq C (|t\log\rho(t)|^{1/2}+t), \nonumber \\ 
|1 - \max\limits_{\eta \in [0,1]} \lambda_{\mathrm{max}}(A(y,s)A^{-1}((1-\eta)x + \eta \xi,t))| \leq C (|t\log\rho(t)|^{1/2}+t). \nonumber
  \end{gather}
Hence, to deduce \eqref{condition_min_eigenvalue}, \eqref{condition_max_eigenvalue}, we need to demonstrate that
\begin{equation}\label{est9}
\lim\limits_{t\downarrow 0}(|t\log\rho(t)|^{1/2}+t)\log\rho(t)=0.
\end{equation}
Since $\rho(t)\uparrow +\infty$ as $t\downarrow 0$, for sufficiently small $t$, we have $\log^{3/2}\rho(t)\ll\rho^{\frac{1}{2\gamma}}(t)$, and \eqref{est9} follows from \eqref{est4}. This completes the proof of the main estimate \eqref{mainestimate}. 

The estimation \eqref{est5} follows from \eqref{mainestimate}.
    Indeed, we can select $(0,0) = (y,s) = (\xi,\tau)$ in \eqref{mainestimate} if the conditions of the Lemma are satisfied.
    By Lemma \ref{lemma:equivalence_geodesic_frozen_norm} we have
    \[
    d^2(x,0,t) \leq C_2^2 \left\lVert x  \right\rVert_{\widetilde{A}}^2 \leq C_2^{2} 4 t \log \rho(t).
    \]
    Now $(0,0) \in \Omega_g((x,t),r)$ if $\rho(t)$ fulfills
    \[
       C_2^{2} \log \rho(t) <  \frac{N}{2} \log \left( C_{\widetilde{A}}^{2/N} \frac{r}{t} \right), 
    \]
    or, equivalently 
    \begin{equation} \label{omega_inside_scaled_upward_ball}
         \rho(t) t^{C_2^{-2} \frac{N}{2}} <  C_{\widetilde{A}}^{C_2^{-2}}r^{C_2^{-2}\frac{N}{2}},
    \end{equation}
    for sufficiently small $t$. The estimate \eqref{omega_inside_scaled_upward_ball} is a consequence of Lemma~\ref{lemma:equivalence_geodesic_frozen_norm} and \eqref{est4}, and therefore \eqref{est5} follows from \eqref{mainestimate}.
   \end{proof} 
    Note that Condition \eqref{est4} is satisfied for all $\rho$ as in Example \ref{example:divergent_convergent_integral_test}, independent of the divergence or convergence of the integral \eqref{integral_test}. The main result in Theorem~\ref{theorem:main_result} is valid without the additional requirement \eqref{est4}. 

\section{Proof of Theorem \ref{theorem:main_result}}\label{section:proof_of_main_theorem}
    We will follow the steps of the proof developed for the heat equation in \cite{abdulla2024removability}. 
    Assume that \eqref{integral_test} is convergent and show that $u_* > 0$ at some point of $\Omega$.
    Without loss of generality, we can assume that $\rho \in C^1(0,\delta)$. Indeed, otherwise we select $\rho_1 \in C^1(0,\delta)$ with 
    \[
        \frac{\rho(t)}{2} < \rho_1(t) < \rho(t), \quad 0 < t < \delta,
    \]
    and consider the domain
    \[
        \Omega_1 := \left\{ (x,t) \in \mathbb{R}^{N+1} : \left\lVert x   \right\rVert_{\widetilde{A}}^2 < 4t \log \rho_1(t),~0<t<\delta\right\}. 
    \]
    The domination principle and the convergence of \eqref{integral_test} implies the convergence of \eqref{integral_test} with $\rho_1$, and since $\Omega_1 \subset \Omega \cap \{0 < t < \delta \}$ it follows by Lemma \ref{lemma:regularity_subsets} that the $h$-irregularity of $\mathcal{P}$ for $\Omega_1$ implies the $h$-irregularity of $\mathcal{P}$ for $\Omega$. Without loss of generality, we can also assume that the condition \eqref{est4} is satisfied. Indeed, otherwise we can replace the function $\rho$ with $\rho_1=\min(\rho; t^{-\mu})$, with some $0<\mu<\gamma$. The convergence of the integral \eqref{integral_test} is preserved for $\rho_1$, and \eqref{est4} is satisfied. Since $\Omega_1 \subset \Omega \cap \{0 < t < \delta \}$ as before, $h$-irregularity of $\mathcal{P}$ for $\Omega_1$ implies the $h$-irregularity of $\mathcal{P}$ for $\Omega$.
    
    Consider the function
    \[
        u(x,t) := 1 - \rho^{-1}(t) \exp \left(\frac{\left\lVert x   \right\rVert_{\widetilde{A}}^2}{4 t} \right).
    \]
    This function is positive for $t$ small enough and vanishes on $\partial \Omega \cap \left\{ \left\lVert x   \right\rVert_{\widetilde{A}}^2 = 4 t \log \rho(t)\right\}$.
    Furthermore, it satisfies
    \begin{equation}\label{limit_function_u}
        \lim_{t \downarrow 0} u(0,t) = \limsup_{(x,t) \rightarrow \mathcal{P}, (x,t) \in \Omega} u(x,t) = 1.
    \end{equation}
    For $v := u h_0$ a direct calculation shows that
    \begin{align*}
        L_A v &= (L_A - L_{\widetilde{A}}) (uh_0) + L_{\widetilde{A}} (u h_0)
        = \left( \frac{\rho'(t)}{\rho^2(t)} + \frac{N}{2 t \rho(t)}\right) C_{\widetilde{A}} (4 \pi t)^{-N/2} + (L_A - L_{\widetilde{A}})(h_0).
    \end{align*}
    Note that $L_{\widetilde{A}}h_0=0$, and the operator $L_A - L_{\widetilde{A}}$ only contains space derivatives.
    Furthermore, we have
    \begin{align*}
        (L_A - L_{\widetilde{A}})( h_0) 
        = \frac{h_0}{2t}\left( \sum_{i,j=1}^N (A - \widetilde{A})_{ij}\widetilde{A}^{-1}_{ij} - \frac{1}{2t} (\widetilde{A}^{-1} x)^\top (A - \widetilde{A}) (\widetilde{A}^{-1} x) + b^\top \widetilde{A}^{-1} x\right),
    \end{align*}
    where the components of the vector $b$ are given by $b_i(x,t) = \sum_{j=1}^N \partial_{x_j} a_{ij}(x,t)$.
    Our goal is now to find a correction function $w_n$ such that $v + w_n$ is $L_A$-subparabolic on $\Omega_n = \Omega \cap \{ t > n^{-1}\}$. To this end, we claim that there exist functions $w_n$ such that  
        \begin{enumerate}[label= \roman*)]
        \item $L_A w_n = - \frac{N}{2 t \rho(t)} C_{\widetilde{A}} (4 \pi t)^{-N/2} - |(L_A - L_{\widetilde{A}})( h_0)|$ in $\Omega_n$;
        \item $w_n < 0$ in $\Omega_n$;
        \item $\frac{w_n(0,t)}{h_0(0,t)} \geq - \frac{1}{2}$ for $n^{-1} \leq t \leq T$, for some fixed $0 < T < \delta$ and $n\gg1$.
    \end{enumerate}
    These assumptions allow us to construct a positive lower bound for $u_*$ via the maximum principle. 
    The assumptions imply that $\widetilde{u}_n := \theta^{-1} (v + w_n)$ is subparabolic in $\Omega_n$, where $\theta$ is chosen such that the estimates \eqref{mainestimate} and \eqref{est5} of Lemma~\ref{lemma:estimate_fundamental_solution_with_asymptotic_expansion} are satisfied.
    The parabolic boundary of $\Omega_n$ contains two parts. For $n$ large enough, we have
    \begin{align*}
        \widetilde{u}_n = \theta^{-1} (v + w_n) \leq 0 &\leq u_n \qquad\text{on } \partial \Omega_n \cap \{ n^{-1} < t < \delta\},\\
        \widetilde{u}_n = \theta^{-1} (v + w_n) 
        \leq \theta^{-1} h_0 \leq h &= u_n \qquad \text{on } \partial \Omega_n \cap \{ t = n^{-1}\}.
    \end{align*}
    By the maximum principle, we can therefore estimate
    \[
        \widetilde{u}_n = \theta^{-1} (v + w_n) \leq u_n \qquad \text{in } \Omega_n \cap \{ t < \delta\}.
    \]
    By iii) and $\eqref{limit_function_u}$ it follows that there is a sufficiently small $T$ such that for all $n \gg 1$ 
    \[
        \widetilde{u}_n(0,T) = \theta^{-1} (v(0,T) + w_n(0, T)) > \frac{1}{3} \theta^{-1} h_0(0,T) > \frac{1}{k} h(0, T),
    \]
    where we select $k > 3 \theta^{2}$ and use the estimate \eqref{est5} of Lemma~\ref{lemma:estimate_fundamental_solution_with_asymptotic_expansion}. Let $\widetilde{u}$ be the solution of
    \[
    \left\{ \begin{aligned}
        L_A \widetilde{u} &= 0 & \text{in }& \Omega_T:= \Omega \cap \{T < t < \delta\},\\
        \widetilde{u} &= \frac{1}{k+1} h & \text{on }& \left\{(x,T) : |x| \leq \varepsilon \right\},\\
        \widetilde{u} &= 0 & \text{on }& \partial_p \Omega_T \setminus \left\{(x,T) : |x| \leq \varepsilon \right\},
    \end{aligned}
    \right.
    \]
    for some small $\varepsilon > 0$. By the maximum principle, it follows that $u_n$ is bigger than $\widetilde{u}$ in $\Omega_T$ and since this lower bound is not identically zero and is independent of $n$ it follows that $u_* \not\equiv 0$. 
    It remains to find the suitable functions $w_n$. 
    Using the representation formula, we define
    \[
    w_n(x,t) := - \int \limits_{n^{-1}}^t \int \limits_{\Omega(\tau)} \Gamma_A(x,t,\xi,\tau) \left(\frac{N}{2 \tau \rho(\tau)} C_{\widetilde{A}} (4 \pi \tau)^{-N/2} + |(L_A - L_{\widetilde{A}})(h_0)(\xi,\tau)|\right) \,\mathrm{d}\xi \mathrm{d}\tau
    \]
    where
    \[
        \Omega(\tau) := \left\{\xi \in \mathbb{R}^{N} : \left\lVert \xi   \right\rVert_{\widetilde{A}}^2 < 4 \tau \log \rho(\tau)\right\}.
    \]
    This function has the properties i) and ii), and it remains to show property iii).\\
    We split the problem into two parts:
    \begin{align}
        \left| \frac{w_n(0,t)}{h_0(0,t)}\right| &= I_1 + I_2,\label{est13}\\
        I_1 &:= \frac{N}{2}\int \limits_{n^{-1}}^t \int \limits_{\Omega(\tau)} \Gamma_A(0,t,\xi,\tau)\frac{1}{\tau \rho(\tau)} \left(\frac{\tau}{t} \right)^{-N/2} \,\mathrm{d}\xi \mathrm{d}\tau,\nonumber\\
        I_2 &:= \int \limits_{n^{-1}}^t \int \limits_{\Omega(\tau)}  \frac{\Gamma_A(0,t,\xi,\tau)}{h_0(0,t)}  |(L_A - L_{\widetilde{A}})(h_0)(\xi,\tau)|\,\mathrm{d}\xi \mathrm{d}\tau.\nonumber
    \end{align}
To control $I_1+I_2$, we first demonstrate that under our assumptions the integrand of $I_2$ can be estimated as follows
\begin{equation} \label{assumption_estimate_L_L_constant}
        \frac{|(L_A - L_{\widetilde{A}})(h_0)(\xi,\tau)|}{h_0(0,t)} \leq C\kappa(\tau)\Big(\frac{\tau}{t}\Big)^{-N/2} \frac{1}{\tau \rho(\tau)}
\end{equation}
for $(\xi,\tau) \in \Omega$, $\kappa(\tau) :=\min (1; \tau^\gamma\rho(\tau))$, and some generic positive constant $C$. We have
    \begin{gather}
        \frac{|(L_A - L_{\widetilde{A}})(h_0)(\xi,\tau)|}{h_0(0,t)}\leq \frac{h_0(\xi,\tau)}{\tau h_0(0,t)} \Big ( \Big|\sum_{i,j=1}^N (A - \widetilde{A})_{ij}\widetilde{A}^{-1}_{ij}\Big| +  \left|b ^\top \widetilde{A}^{-1} \xi \right| \nonumber\\
       +\frac{1}{\tau} \left|(\widetilde{A}^{-1} \xi)^\top(A - \widetilde{A}) (\widetilde{A}^{-1}\xi)\right| \Big )
        \leq \frac{C h_0(\xi,\tau)}{h_0(0,t)\tau}\Big [\left\lVert A -\widetilde{A} \right\rVert + |\xi|+\frac{1}{\tau} \left\lVert A-\widetilde{A} \right\rVert \left\lVert \xi \right\rVert_{\widetilde{A}}^2 \Big ] \label{est10}
    \end{gather}
    Noting that
    \[ \left\lVert A -\widetilde{A} \right\rVert \leq C(|\xi|+\tau), \ |\xi|\leq C\left\lVert \xi \right\rVert_{\widetilde{A}} \leq 2C\sqrt{\tau\log\rho(\tau)}, \]
    and since $\tau\log\rho(\tau)\to 0, \log\rho(\tau)\to+\infty$ as $\tau\downarrow 0$, from \eqref{est10} it follows that for sufficiently small $\tau$ we have
    \begin{equation}\label{est11} 
     \frac{|(L_A - L_{\widetilde{A}})(h_0)(\xi,\tau)|}{h_0(0,t)} \leq C \Big(\frac{\tau}{t}\Big)^{-N/2}\tau^{-1/2}\log^{3/2}\rho(\tau).
     \end{equation}
    Since $\log^{3/2}\rho(\tau) \ll \rho^{\frac{1-2\gamma}{2\gamma}}(\tau)$, for sufficiently small $\tau$, from \eqref{est11} and \eqref{est4},
    \eqref{assumption_estimate_L_L_constant} follows.
   
    Hence, using  \eqref{assumption_estimate_L_L_constant}, from \eqref{est13} we obtain the estimate
    \begin{align*}
        &\frac{N}{2} \int \limits_{n^{-1}}^t \int \limits_{\Omega(\tau)}  \Gamma_A(0,t,\xi,\tau)  \frac{1}{\tau \rho(\tau)} \left(\frac{\tau}{t} \right)^{-N/2}\,\mathrm{d}\xi \mathrm{d}\tau \\
        &\leq \left| \frac{w_n(0,t)}{h_0(0,t)}\right| \leq \frac{N + 2 C}{2} \int \limits_{n^{-1}}^t \int \limits_{\Omega(\tau)}  \Gamma_A(0,t,\xi,\tau)  \frac{1}{\tau \rho(\tau)} \left(\frac{\tau}{t} \right)^{-N/2}\,\mathrm{d}\xi \mathrm{d}\tau.
    \end{align*}
    By applying the estimate \eqref{arsest} of Lemma~\ref{lemma:aronson_estimate_fundamental_solution} for the fundamental solution we deduce the estimate
   \begin{gather}
   \frac{NK}{2}\int \limits_{n^{-1}}^{t} \frac{1}{\tau \rho(\tau)} \left(\frac{\tau}{t} \right)^{-\frac{N}{2}} \int \limits_{\Omega(\tau)}  (4 \pi \alpha_1 (t - \tau))^{-\frac{N}{2}} \exp \left(- \frac{|\xi|^2}{4\alpha_1(t-\tau)} \right) \,\mathrm{d}\xi \mathrm{d}\tau \leq 
  \left| \frac{w_n(0,t)}{h_0(0,t)}\right| \nonumber\\   \leq
   \frac{N + 2 C}{2 K}\int \limits_{n^{-1}}^{t} \frac{1}{\tau \rho(\tau)} \left(\frac{\tau}{t} \right)^{-\frac{N}{2}} \int \limits_{\Omega(\tau)}  (4 \pi \alpha_2 (t - \tau))^{-\frac{N}{2}} \exp \left(- \frac{|\xi|^2}{4\alpha_2(t-\tau)} \right) \,\mathrm{d}\xi \mathrm{d}\tau.\label{est14}
  \end{gather} 
We now split the time integral into $\int_{n^{-1}}^t = \int_{t/2}^t + \int_{n^{-1}}^{t/2}$, and as in \cite[Estimates (64) and (65)]{abdulla2024removability} prove the following estimates:
\begin{gather*}
\int \limits_{t/2}^{t} \frac{1}{\tau \rho(\tau)} \left(\frac{\tau}{t} \right)^{-\frac{N}{2}} \int \limits_{\Omega(\tau)}  (4 \pi \alpha_i (t - \tau))^{-\frac{N}{2}} \exp \left(- \frac{|\xi|^2}{4\alpha_i(t-\tau)} \right) \,\mathrm{d}\xi \mathrm{d}\tau \leq C\int \limits_{t/2}^t \frac{\mathrm{d}\tau}{\tau\rho(\tau)}, \nonumber\\
\int \limits_{n^{-1}}^{t/2} \frac{1}{\tau \rho(\tau)} \left(\frac{\tau}{t} \right)^{-\frac{N}{2}} \int \limits_{\Omega(\tau)}  (4 \pi \alpha_i (t - \tau))^{-\frac{N}{2}} \exp \left(- \frac{|\xi|^2}{4\alpha_i(t-\tau)} \right) \,\mathrm{d}\xi \mathrm{d}\tau \leq C\int \limits_{n^{-1}}^{t/2} \frac{\log^{\frac{N}{2}}\rho(\tau)}{\tau\rho(\tau)}\mathrm{d}\tau. \nonumber\\ 
\end{gather*}
Since the integral \eqref{integral_test} is convergent, from \eqref{est14} it follows that $w_n$ satisfies the desired property iii), and hence $u_*\not\equiv 0$, and the proof of the $h$-irregularity of the boundary singularity point $\mathcal{P}$ is completed. \\

For the second part of the proof, we assume that \eqref{integral_test} diverges. Without loss of generality, we can assume that
    \begin{align}
        \rho &\in C^1(0,\delta), \label{est17}\\
        0 &\geq \frac{t \rho'(t)}{\rho(t)} \geq -L > - \frac{N}{2},  \label{control_derivative_rho}\\
        \rho(t) &> |\log t|, \quad 0 < t < \delta, \label{rho_bigger_log}
    \end{align}
    for some constant $L>0$, and that \eqref{est4} is satisfied. Indeed, the assumptions are removed exactly as in \cite[Sec. V.A]{abdulla2024removability}: $\rho$ is replaced by a function $\rho_1\ge\rho$ for which the integral \eqref{integral_test} is still divergent and, due to $\Omega \cap \{0<t<\delta\}\subset\{\|x\|^2_{\widetilde{A}}<4t\log\rho_1(t)\}$, by
Lemma \ref{lemma:regularity_subsets} the $h$-regularity of $\mathcal{P}$ for the larger set implies the $h$-regularity of $\mathcal{P}$ for $\Omega$. 
Removability of the condition \eqref{est4} fits into the elegant proof of the removability of the differential inequality \eqref{control_derivative_rho}. Identification of the subset $M$ (\cite[(88)]{abdulla2024removability}) of the time interval, where functions $\rho$ with divergent integral \eqref{integral_test} satisfy the inequality \eqref{control_derivative_rho}, imply that 
by construction \cite[(92)]{abdulla2024removability}, $\rho(t) \leq |\log t|^3$ on $M$. Therefore, for $t\in M$, it also satisfies \eqref{est4}.

    Our goal is now the construction of a family of functions $\widetilde{u}_n$ with the following properties:
    \begin{enumerate}[label= \roman*)]
        \item $\widetilde{u}_n$ is $h$-superparabolic; 
        \item $\widetilde{u}_n(x,t) \geq 0$ in $\Omega_n$;
        \item $|1 - \widetilde{u}_n(x,n^{-1})| < \frac{1}{2}$;
        \item For all $\varepsilon > 0$ there exists a number $T < \delta$ such that for all $t_0 < T$ and for arbitrary sufficiently large $n$ we have $\widetilde{u}_n(x,t_0) < \varepsilon$. 
    \end{enumerate}
    For a family of functions with these properties, the maximum principle implies that $ \frac{u_n}{h} \leq 2 \widetilde{u}_n$ in $\Omega_n$. In particular $\frac{u_n(x , t_0)}{h(x,t_0)} \leq 2 \widetilde{u}_n(x,t_0) < 2 \varepsilon$, for all large $n$ and therefore $\frac{u_*(x,t_0)}{h(x,t_0)} \leq 2 \varepsilon$. By the maximum principle, it follows that $\frac{u_*(x,t)}{h(x,t)} \leq 2 \varepsilon$ in $\Omega \cap \{t > t_0\}$. But since $\varepsilon$ is arbitrary it follows that $u_* \equiv 0$.\\

    Let us now construct a suitable family of $h$-superparabolic functions. To this end, we again use the functions $v$ and $w_n$ from above. Fix $\widetilde L\in(L,\frac N2)$ and set $\widetilde w_n:=\frac{N-2\widetilde L}{N}\,w_n$.
At the points where $(L_A-L_{\widetilde A})(h_0)\ge0$, due to the property \eqref{control_derivative_rho} we have
\[
L_A[v+\widetilde w_n]=\Big(\frac{\rho'(t)}{\rho^2(t)}+\frac{\widetilde L}{t\rho(t)}\Big)
C_{\widetilde A}(4\pi t)^{-N/2}+\frac{2\widetilde L}{N}(L_A-L_{\widetilde A})(h_0)\ge0.
\]
At points where $(L_A-L_{\widetilde A})(h_0)<0$ we get
\[
L_A[v+\widetilde w_n]=\Big(\frac{\rho'(t)}{\rho^2(t)}+\frac{\widetilde L}{t\rho(t)}\Big)
C_{\widetilde A}(4\pi t)^{-N/2}+\frac{2(N-\widetilde L)}{N}(L_A-L_{\widetilde A})(h_0).
\]
Estimate \eqref{assumption_estimate_L_L_constant} with $\tau=t$ reads
\[
|(L_A-L_{\widetilde A})(h_0)(x,t)|\leq C\kappa(t)\,C_{\widetilde A}(4\pi t)^{-N/2}\frac{1}{t\rho(t)},
\qquad \kappa(t)=\min(1;t^\gamma\rho(t)),
\]
for $(x,t)\in\Omega$ with sufficiently small $t$. Hence, by \eqref{control_derivative_rho} and \eqref{est4} we have
\[
L_A[v+\widetilde w_n] \geq \left( \widetilde{L}-L-\frac{2(N-\widetilde L)}{N}\,C\kappa(t)\right)
\frac{C_{\widetilde A}(4\pi t)^{-N/2}}{t\rho(t)}\ge0
\]
for all $0<t<T$ with sufficiently small $T$. Decreasing $\delta$ if necessary,
we may assume $T=\delta$, so that $v+\widetilde w_n$ is $L_A$-superparabolic in $\Omega_n$.

To establish the remaining three properties, we will conduct an asymptotic analysis of
    \[
        \int \limits_{n^{-1}}^t \int \limits_{\Omega(\tau)}  \Gamma_A(0,t,\xi,\tau)  \frac{1}{\tau \rho(\tau)} \left(\frac{\tau}{t} \right)^{-N/2}\,\mathrm{d}\xi \mathrm{d}\tau
    \]
    as $t \rightarrow 0$.
As in \cite{abdulla2024removability}, we split $\int_{n^{-1}}^t=\int_{n^{-1}}^{t\mu(t)}+\int_{t\mu(t)}^t=:I+J$ with $\mu(t):=k\log^{-2}\rho(t)$ and a constant $0 < k < 1$ is at our disposal. Precisely as in \cite[(70),(71)]{abdulla2024removability}, the assumption \eqref{control_derivative_rho} implies
\begin{equation}\label{monotonicitiy_t_log_rho_t}
        (\tau \log \rho(\tau))' = \log \rho(\tau) + \frac{\tau \rho'(\tau)}{\rho(\tau)} > 0
\end{equation}
and
\begin{equation}\label{limit_fraction_log_rho}
        \lim_{t \rightarrow 0+} \frac{\log \rho(t \mu(t))}{\log \rho(t)} = 1.    
    \end{equation}
Hence, since $\|\xi\|^2_{\widetilde{A}}<4\tau\log\rho(\tau)$ in $\Omega(\tau)$, for every $\varepsilon>0$ there is $T>0$ such
that for all $t<T$
\begin{equation} \label{lower_bound_easy_exponential}
        \exp \left(- \frac{\left\lVert \xi   \right\rVert_{\widetilde{A}}^2}{4(t - \tau)}
        \right) > 1 - \varepsilon.
\end{equation}
Using
\[
        1 \leq \frac{t}{t - \tau} = 1 + \frac{\tau}{t - \tau} \leq 1 + \frac{\mu(t)}{1 - \mu(t)} \downarrow 1, \quad t \downarrow 0,
\]
we get as in \cite{abdulla2024removability} that for every $\varepsilon>0$ and all $t<T$, $n$ large,
    \begin{align}
        &(1 - \varepsilon) \frac{\omega_{N, \widetilde{A}}}{\pi^{N/2}} \int_{n^{-1}}^{t \mu(t)} \frac{\log^{N/2} \rho(\tau)}{\tau \rho(\tau)} \,\mathrm{d} \tau \nonumber\\
        \leq &\int \limits_{n^{-1}}^{t \mu(t)} \int \limits_{\Omega(\tau)}  (4 \pi(t - \tau))^{-N/2} \exp \left(- \frac{\left\lVert \xi  \right\rVert_{\widetilde{A}}^2}{4(t - \tau)}
        \right) \frac{1}{\tau \rho(\tau)} \left(\frac{\tau}{t} \right)^{-N/2}\,\mathrm{d}\xi \mathrm{d}\tau \label{est20}\\
        \leq & (1 + \varepsilon) \frac{\omega_{N, \widetilde{A}}}{\pi^{N/2}} \int_{n^{-1}}^{t \mu(t)} \frac{\log^{N/2} \rho(\tau)}{\tau \rho(\tau)} \,\mathrm{d} \tau,\nonumber
    \end{align}
    where $\omega_{N, \widetilde{A}} :=  \lvert \{ \xi : \lVert \xi \rVert_{\widetilde{A}} < 1 \} \rvert$.
   From Corollary \ref{corollary:small_bounds_fundamental_solution} it follows that for all $\theta > 1$ and sufficiently small $t$ we have an estimate
    \begin{align}
        &\int \limits_{n^{-1}}^{t \mu(t)} \frac{1}{\tau \rho(\tau)} \left(\frac{\tau}{t} \right)^{-N/2} \left( \theta^{-1} \int \limits_{\Omega_1(\tau)} C_{\widetilde{A}} (4 \pi (t - \tau))^{-N/2} \exp \left(-\frac{d^2(0,\xi,t)}{4(t - \tau)} \right) \,\mathrm{d}\xi + \right.\nonumber\\
        & \qquad \qquad \qquad \qquad \qquad \left.+ \int \limits_{\Omega_2(\tau)}  \Gamma_A(0,t,\xi,\tau) \mathrm{d}\xi \right) \mathrm{d}\tau \nonumber\\
        &\leq \int \limits_{n^{-1}}^{t \mu(t)} \int \limits_{\Omega(\tau)}  \Gamma_A(0,t,\xi,\tau)  \frac{1}{\tau \rho(\tau)} \left(\frac{\tau}{t} \right)^{-N/2}\,\mathrm{d}\xi \mathrm{d}\tau \label{est21}\\
        \leq &\int \limits_{n^{-1}}^{t \mu(t)} \frac{1}{\tau \rho(\tau)} \left(\frac{\tau}{t} \right)^{-N/2} \left( \theta \int \limits_{\Omega_1(\tau)}  C_{\widetilde{A}} (4 \pi (t - \tau))^{-N/2} \exp \left(-\frac{d^2(0,\xi,t)}{4(t - \tau)}\right)\,\mathrm{d}\xi + \right. \nonumber\\
        &  \qquad \qquad \qquad \qquad \qquad \left.+ \int \limits_{\Omega_2(\tau)}  \Gamma_A(0,t,\xi,\tau) \mathrm{d}\xi \right) \mathrm{d}\tau,\nonumber
    \end{align}
    where we split $\Omega(\tau)$ into $\Omega_1(\tau) := \Omega(\tau) \cap \Omega_A((0,t),r)$ and $\Omega_2(\tau) := \Omega(\tau) \setminus \Omega_A((0,t),r)$. 
   We will now show that for $\tau < t \mu(t)$ and $t$ small enough 
    \begin{equation}\label{omega_2_is_empty}
   \Omega_2(\tau) = \emptyset
    \end{equation}
    for all $(x,t) \in \Omega$. 
    To verify \eqref{omega_2_is_empty}, we demonstrate that $\Omega(\tau)\subset\Omega_A((x,t),r)$. Let $\xi\in\Omega(\tau)$, i.e.,
$\|\xi\|^2_{\widetilde A}<4\tau\log\rho(\tau)$. By Remark \ref{remark:relation_singularity_heat_balls} it suffices to prove that
$(\xi,\tau)\in\Omega_g\big((x,t),r\theta^{-2/N}\big)$, i.e.,
\[
\frac{d^2(x,\xi,t)}{4(t-\tau)}<\frac N2\log\frac{\big(C_{\widetilde A}/\theta\big)^{2/N} r}{t-\tau}.
\]
By Lemma \ref{lemma:equivalence_geodesic_frozen_norm} with $(y,s)=(0,0)$,
we have $d^2(x,\xi,t)\leq C_2^2\|x-\xi\|^2_{\widetilde A}$ with $C_2 \rightarrow 1$. It remains to show that
\[
\|x-\xi\|^2_{\widetilde A}\leq\frac{2N}{C_2^2}(t-\tau)\log\frac{\big(C_{\widetilde A}/\theta\big)^{2/N} r}{t-\tau}.
\]
From \eqref{monotonicitiy_t_log_rho_t} it follows that $4\tau\log\rho(\tau)<4t\mu(t)\log\rho(t\mu(t))$, and by \eqref{limit_fraction_log_rho}, for all
$\widetilde\varepsilon>0$ there exists $t$ small enough such that $\log\rho(t\mu(t))<(1+\widetilde\varepsilon)\log\rho(t)$.
By the definition of $\mu(t)$ it follows that
\[
\|\xi\|^2_{\widetilde A}<4\tau\log\rho(\tau)<4(1+\widetilde\varepsilon)k\,\frac{t}{\log\rho(t)} .
\]
Since $\|x\|^2_{\widetilde A}<4t\log\rho(t)$, we get
$2\|x\|_{\widetilde A}\|\xi\|_{\widetilde A}\le8(1+\widetilde\varepsilon)^{1/2}k^{1/2}t$ and therefore
\[
\|x-\xi\|^2_{\widetilde A} \leq 4t\log\rho(t)+Ck^{1/2}t
\]
for sufficiently small $t$. On the other hand, $(1-\mu(t))t\leq t-\tau\leq t$ implies
\[
\frac{2N}{C_2^2}(t-\tau)\log\frac{\big(C_{\widetilde A}/\theta\big)^{2/N} r}{t-\tau}\ge\frac{2N(1-\mu(t))}{C_2^2}\,t\log\frac{\big(C_{\widetilde A}/\theta\big)^{2/N} r}{t}.
\]
It is therefore enough to show that, with $a(t):=C_2^2/(1-\mu(t))$,
\[
e^{a(t)Ck^{1/2}/4}(\big(C_{\widetilde A}/\theta\big)^{2/N} r)^{-N/2}\rho(t)^{a(t)}t^{N/2}<1 .
\]
Since $C_2 \rightarrow 1$ and $\mu(t) \rightarrow 0$, we have $a(t) \rightarrow 1$, hence $a(t)\gamma<\frac12\leq\frac N2$ for $t$ small, and by \eqref{est4}
$\rho(t)^{a(t)}t^{N/2}\leq t^{N/2-a(t)\gamma}\rightarrow 0$. Thus the last inequality holds for $t$ small, and \eqref{omega_2_is_empty} follows. 
 To estimate $\Omega_1(\tau)$-integral in \eqref{est21}, we use \eqref{equivalence_geodesic_frozen_norm} and \eqref{lower_bound_easy_exponential} to show that for all $\varepsilon > 0$ there exists a $T > 0$ such that for all $t < T$ \begin{equation*}\label{estimate_exponential_geodesic_distance}
    \exp \left(-\frac{d^2(0,\xi,t)}{4(t - \tau)} \right)  \geq 1 - \varepsilon.
    \end{equation*}
   From \eqref{est20},\eqref{est21} it follows that for all sufficiently small $t$, and for all $n$ large enough we have an estimate 
   \begin{align}\label{lower_upper_bound_w_h_in_gamma}
        &(1 - \varepsilon) \theta^{-1} \frac{C_{\widetilde{A}} \omega_{N, \widetilde{A}}}{\pi^{N/2}} \int_{n^{-1}}^{t \mu(t)} \frac{\log^{N/2} \rho(\tau)}{\tau \rho(\tau)} \,\mathrm{d} \tau \notag\\
        \leq &\int \limits_{n^{-1}}^{t \mu(t)} \int \limits_{\Omega(\tau)}  \Gamma_A(0,t,\xi,\tau)  \frac{1}{\tau \rho(\tau)} \left(\frac{\tau}{t} \right)^{-N/2}\,\mathrm{d}\xi \mathrm{d}\tau \\
        \leq & (1 + \varepsilon) \theta \frac{C_{\widetilde{A}} \omega_{N, \widetilde{A}}}{\pi^{N/2}} \int_{n^{-1}}^{t \mu(t)} \frac{\log^{N/2} \rho(\tau)}{\tau \rho(\tau)} \,\mathrm{d} \tau. \notag
    \end{align}
     Set $\bar\kappa(t) := \sup_{0 < \tau\leq t} \kappa(\tau)$, by \eqref{est4}, $\bar\kappa(t) \rightarrow 0$ as $t \downarrow 0$. By \eqref{assumption_estimate_L_L_constant}, $0\leq I_2\leq\frac{2C}{N}\bar\kappa(t)\,I_1$, hence
$I_1\leq|w_n(0,t)/h_0(0,t)|\leq\big(1+\tfrac{2C}{N}\bar\kappa(t)\big)I_1$. 
    For $\theta \downarrow 1$ it follows as in \cite[(72)]{abdulla2024removability} that
    \begin{equation}\label{asymptotics_w_h_0}
        \lim_{t \downarrow 0} \lim_{n \uparrow \infty} \frac{\frac{w_n(0,t)}{h_0(0,t)}}{-\frac{N C_{\widetilde{A}} \omega_{N,\widetilde{A}}}{2 \pi^{N/2}} \int_{n^{-1}}^{t \mu(t)} \frac{\log^{N/2} \rho(\tau)}{\tau \rho(\tau)}\mathrm{d}\tau } = 1,
    \end{equation}
    provided that integral $J$ is bounded.
    The boundedness of $J$ follows from the estimates of $I_5$ and $I_6$ below, together with the boundedness of \begin{equation}\label{estimate_integral_test_rest_term}
        \int_{t \mu(t)}^t \frac{\log^{N/2} \rho(\tau)}{\tau \rho(\tau)} \,\mathrm{d} \tau.
    \end{equation}
As in \cite{abdulla2024removability} (see the estimates following (72)), we split this integral at $\widetilde\theta t$ for some $\widetilde{\theta} > 0$. The part over
$(\widetilde\theta t,t)$ is at most $\log\widetilde\theta^{-1}$, and the part over $(t\mu(t),\widetilde\theta t)$ is bounded by
$\int_{t\mu(t)}^{\widetilde\theta t}\frac{\mathrm{d}\tau}{\tau\rho^{1/2}(\tau)}$, which is bounded by \eqref{integral_estimate_tilde_theta}.
Let us now analyze $\frac{w_n}{h_0}$ in $\Omega_n$:
    \[
    \frac{w_n(x,t)}{h_0(x,t)} = - \int \limits_{n^{-1}}^t \int \limits_{\Omega(\tau)} \frac{\Gamma_A(x,t,\xi,\tau)}{h_0(x,t)} \left(\frac{N}{2 \tau \rho(\tau)} C_{\widetilde{A}} (4 \pi \tau)^{-N/2} + |(L_A - L_{\widetilde{A}})(h_0)(\xi,\tau)|\right) \,\mathrm{d}\xi \mathrm{d}\tau.
    \]
   We again use \eqref{assumption_estimate_L_L_constant} to estimate
    \begin{align*}
    &\frac{N}{2} \int \limits_{n^{-1}}^t \int \limits_{\Omega(\tau)} \Gamma_A(x,t,\xi,\tau) \frac{1}{\tau \rho(\tau)} \left(\frac{\tau}{t} \right)^{-N/2} \exp \left(\frac{\left\lVert x \right\rVert_{\widetilde{A}}^2}{4t} \right)\,\mathrm{d}\xi \mathrm{d}\tau 
    \leq \left|\frac{w_n(x,t)}{h_0(x,t)}\right| \\ 
    \leq &\frac{N + 2C\bar\kappa(t)}{2} \int \limits_{n^{-1}}^t \int \limits_{\Omega(\tau)} \Gamma_A(x,t,\xi,\tau) \frac{1}{\tau \rho(\tau)} \left(\frac{\tau}{t} \right)^{-N/2} \exp \left(\frac{\left\lVert x \right\rVert_{\widetilde{A}}^2}{4t} \right)\,\mathrm{d}\xi \mathrm{d}\tau.
    \end{align*}
    We split the time integral into $\int_{n^{-1}}^t = \int_{\widetilde{\theta} t}^t + \int_{t \mu(t)}^{\widetilde{\theta} t} + \int_{n^{-1}}^{t\mu(t)} =: I_5 + I_6 + I_7$ for some suitable $\widetilde{\theta} > 0$ and then split $\Omega(\tau)$ into $\Omega_1(\tau) = \Omega(\tau) \cap \Omega_A((x,t),r)$ and $\Omega_2(\tau) = \Omega(\tau) \setminus \Omega_A((x,t),r)$, which splits the integrals into $I_{51}, I_{52}, I_{61}, I_{62}, I_{71}, I_{72}$.
    We will first focus on the integrals corresponding to $\Omega_2(\tau)$ where we can estimate the fundamental solution by $(4 \pi r)^{-N/2}$.
    First, we note that $I_{72} = 0$ since $\Omega_2(\tau) = \emptyset$ by \eqref{omega_2_is_empty}. 
Furthermore, since $\Gamma_A \leq (4\pi r)^{-N/2}$ on $\Omega_2(\tau)$ and $|\Omega(\tau)|= \omega_{N,\widetilde A}(4\tau\log\rho(\tau))^{N/2}$,
\[
I_{52}+I_{62}\leq C\,r^{-N/2}\,\frac{1}{h_0(x,t)}\int_{t\mu(t)}^{t}\frac{\log^{N/2}\rho(\tau)}{\tau\rho(\tau)}\,\mathrm{d}\tau .
\]
By \eqref{estimate_integral_test_rest_term} the integral is bounded, and for $(x,t)\in\Omega$ we have by \eqref{est4} that
$$
\frac{1}{h_0(x,t)} \leq C_{\widetilde A}^{-1}(4\pi t)^{N/2}\rho(t)=\mathcal{O}(t^{N/2-\gamma})\rightarrow 0, \quad t\downarrow 0.$$
Hence $I_{52}+I_{62} \rightarrow 0$.
    It remains to analyze the integrals $I_{51}, I_{61}, I_{71}$. First we will show that $I_{51}, I_{61}$ are bounded.
    By Corollary \ref{corollary:small_bounds_fundamental_solution} and \eqref{equivalence_geodesic_frozen_norm} on $\Omega_1(\tau)$ we have
$$
\Gamma_A(x,t,\xi,\tau) \leq \theta C_{\widetilde A}(4\pi(t-\tau))^{-N/2}
\exp\left(-C_1^2 \frac{\|x-\xi\|^2_{\widetilde A}}{4(t-\tau)}\right).$$
Using the identity
 \begin{align*}
        \frac{\left\lVert x - \xi \right\rVert_{\widetilde{A}}^2}{4(t - \tau)} - \frac{\left\lVert x  \right\rVert_{\widetilde{A}}^2}{4t} &= \frac{\left\lVert \xi \sqrt{t/\tau} - x \sqrt{\tau/t} \right\rVert_{\widetilde{A}}^2}{4 (t- \tau)} - \frac{\left\lVert \xi   \right\rVert_{\widetilde{A}}^2}{4 \tau},
    \end{align*}
the bounds
    \begin{align*}
        \exp \left(\frac{(1 - C_1^{2})\left\lVert x  \right\rVert_{\widetilde{A}}^2}{4t} \right)  &\leq \rho^{1 - C_1^{2}}(t) \leq \rho^{1 - C_1^{2}}(\tau), \qquad
        \exp \left(C_1^{2} \frac{\left\lVert \xi  \right\rVert_{\widetilde{A}}^2}{4 \tau}\right) \leq \rho^{C_1^{2}}(\tau) \label{estimate_exponential_term_C_1}
    \end{align*}
in $\Omega$, and the substitution $\eta=C_1\xi\sqrt{t/\tau}$,
we obtain as in the estimate of $I_5$ in \cite{abdulla2024removability}
\begin{equation*}
|I_{51}|\leq\theta\,C_1^{-N}\,\frac{N+2C\bar\kappa(t)}{2}\,\log\frac{1}{\widetilde\theta}.
\end{equation*}
    To show that $|I_{61}|$ is bounded, we argue as in \cite[(73)]{abdulla2024removability}. For $\widetilde\theta<\frac{1}{2}$ and
$t\mu(t) \leq \tau \leq \widetilde \theta t$ we have $t-\tau > t/2$ and, in the domain of integration,
\[
-\frac{\|x-\xi\|^2_{\widetilde A}}{4(t-\tau)}+\frac{\|x\|^2_{\widetilde A}}{4t}
< \frac{\langle x,\xi \rangle_{\widetilde A}}{2(t-\tau)}
\leq 4\widetilde\theta^{1/2}\log\rho(\tau).
\]
Hence
\[
|I_{61}|\leq C\int_{t\mu(t)}^{\widetilde\theta t}\frac{\log^{N/2}\rho(\tau)}{\tau\,\rho^{\beta}(\tau)}\,\mathrm{d}\tau,
\qquad \beta:=C_1^2\big(1-4\widetilde\theta^{1/2}\big).
\]
By Lemma \ref{lemma:equivalence_geodesic_frozen_norm} we can take $t$ so small that $C_1^2>\frac9{10}$. For $\widetilde\theta:=\frac1{82}$ we get $\beta > 1/2$ and therefore $\log^{N/2}\rho(\tau)\,\rho^{1/2-\beta}(\tau)\to0$ and
\begin{equation}\label{integral_estimate_tilde_theta}
|I_{61}| \leq C \int_{t\mu(t)}^{t/82}\frac{\mathrm{d}\tau}{\tau\rho^{1/2}(\tau)}\rightarrow0,\qquad t\downarrow0,
\end{equation}
where the limit is proved as in \cite[(74)-(76)]{abdulla2024removability}.
For $I_{71}$ we have $\Omega_1(\tau)=\Omega(\tau)$ for $\tau<t\mu(t)$ by \eqref{omega_2_is_empty}, and by Lemma \ref{lemma:estimate_fundamental_solution_with_asymptotic_expansion} with
$(y,s)=(0,0)$ we may replace $\Gamma_A(x,t,\xi,\tau)$ by $\Gamma_{\widetilde A}(x-\xi,t-\tau)$ up to the factor
$\theta^{\pm1}$. It remains to show that
\[
\left| \frac{\|x\|^2_{\widetilde A}}{4t}-\frac{\|x-\xi\|^2_{\widetilde A}}{4(t-\tau)} \right|
\leq \frac{\tau\|x\|^2_{\widetilde A}}{4t(t-\tau)}+\frac{|\langle x,\xi\rangle_{\widetilde A}|}{2(t-\tau)} + \frac{\lVert \xi \rVert_{\widetilde{A}}^{2}}{4(t - \tau)}
\leq \frac{5k}{\log\rho(t)}+5k^{1/2}
\]
for $(x,t)\in\Omega_n$, $\xi\in\Omega(\tau)$, $n^{-1}\leq\tau\leq t\mu(t)$ and $t$ small. This follows exactly as in
the estimate of $I_7$ in \cite{abdulla2024removability}, using $t-\tau > t/2$, the definition of $\mu(t)$, \eqref{monotonicitiy_t_log_rho_t} and \eqref{limit_fraction_log_rho}.
Choosing $k$ small, the exponential factor in $I_{71}$ is arbitrarily close to $1$. As in \eqref{lower_upper_bound_w_h_in_gamma} we arrive at
    \begin{align*}
        &(1 - \varepsilon) \theta^{-1} \frac{C_{\widetilde{A}} N\omega_{N, \widetilde{A}}}{2 \pi^{N/2}} \int_{n^{-1}}^{t \mu(t)} \frac{\log^{N/2} \rho(\tau)}{\tau \rho(\tau)} \,\mathrm{d} \tau 
        \leq  |I_{71}| \\
        \leq  &(1 + \varepsilon) \theta \frac{C_{\widetilde{A}} (N+2C\bar\kappa(t))\omega_{N, \widetilde{A}}}{2 \pi^{N/2}} \int_{n^{-1}}^{t \mu(t)} \frac{\log^{N/2} \rho(\tau)}{\tau \rho(\tau)} \,\mathrm{d} \tau,
    \end{align*}
    for all $t$ small enough and all sufficiently large $n$.
    With \eqref{asymptotics_w_h_0} and $\bar\kappa(t) \rightarrow 0$ we conclude that
    \[
        \lim_{t \downarrow 0} \lim_{n \uparrow \infty} \frac{\frac{w_n(x,t)}{h_0(x,t)}}{\frac{w_n(0,t)}{h_0(0,t)}} = 1, \quad \text{uniformly for all }x \text{ with } (x,t) \in \Omega_n.
    \]
    By \eqref{est5} of Lemma \ref{lemma:estimate_fundamental_solution_with_asymptotic_expansion} it follows that
    \begin{equation}\label{asymptotic_relation_w_h_gamma_x}
        \lim_{t \downarrow 0} \lim_{n \uparrow \infty} \frac{\frac{w_n(x,t)}{h(x,t)}}{\frac{w_n(0,t)}{h(0,t)}} = 1, \quad \text{uniformly for all }x \text{ with } (x,t) \in \Omega_n.
    \end{equation}
    We claim now that
    \[
        \widetilde{u}_n(x,t) := \left(\sup_{\Omega_n} \left|\frac{\frac{N - 2 \widetilde{L}}{N}w_n(x,t)}{h(x,t)} \right|\right)^{-1} \left(\frac{v(x,t) + \frac{N - 2\widetilde{L}}{N}w_n(x,t)}{h(x,t)}\right) + 1
    \]
    satisfies the required four conditions.
    \begin{enumerate}[label= \roman*)]
        \item Since $v + \frac{N - 2\widetilde{L}}{N}w_n$ is superparabolic, it follows that $\widetilde{u}_n$ is $h$-superparabolic.
        \item $\widetilde{u}_n \geq 0$ since by definition of $v$ we have $\frac{v}{h} \geq 0$ in $\Omega$ and 
        $$\left(\sup_{\Omega_n} \left|\frac{\frac{N - 2\widetilde{L}}{N}w_n(x,t)}{h(x,t)} \right|\right)^{-1} \left(\frac{\frac{N - 2\widetilde{L}}{N}w_n(x,t)}{h(x,t)}\right) \geq -1.$$
        \item By \eqref{est5} we have that $\frac{v}{h} \leq \theta u \leq \theta$ in $\Omega$, by definition $w_n(x,n^{-1}) = 0$ and 
        \[
            \lim_{t \downarrow 0} \lim_{n \uparrow \infty} \left(\sup_{\Omega_n} \left|\frac{\frac{N - 2\widetilde{L}}{N}w_n(x,t)}{h(x,t)} \right|\right)^{-1} = 0
        \]
        by \eqref{asymptotics_w_h_0}. Hence, $\widetilde{u}_n(x,n^{-1}) \rightarrow 1$ for $n \uparrow \infty$ uniformly in $x$.
        \item By \eqref{asymptotic_relation_w_h_gamma_x} it follows that
        \[
        \lim_{t \downarrow 0} \lim_{n \uparrow \infty} \left(\sup_{\Omega_n} \left|\frac{\frac{N - 2\widetilde{L}}{N}w_n(x,t)}{h(x,t)} \right|\right)^{-1} \left(\frac{v(x,t) + \frac{N - 2\widetilde{L}}{N}w_n(x,t)}{h(x,t)}\right) = -1,
        \]
        uniformly for all $x$ with $(x,t) \in \Omega_n$.\\
        Hence, for all $\varepsilon > 0$ there exists a $T < \delta$ such that for all $0 < t_0 < T$ and for arbitrary but sufficiently large $n$ we have $\widetilde{u}_n(x,t_0) < \varepsilon$.
    \end{enumerate}
This completes the proof of Theorem \ref{theorem:main_result}.\qed

\end{document}